\documentclass[11pt,reqno,a4paper]{amsart}
\usepackage[T1]{fontenc}
\usepackage{lmodern,microtype,amsmath,amssymb,mathrsfs,mathtools}
\usepackage{xcolor,enumitem}
\definecolor{ink}{HTML}{175362}
\setlist{nosep,topsep=4pt}
\usepackage[colorlinks=true,linkcolor=ink,
 citecolor=ink,urlcolor=ink,
 pdfauthor={Xuejun Guo and Zhengyu Tao},
 pdfsubject={Mahler measures and derivatives of quadratic Dirichlet L-functions},
 pdftitle={The strong Chinburg conjecture}]{hyperref}

\allowdisplaybreaks[2]
\numberwithin{equation}{section}
\newtheorem{theorem}{Theorem}[section]
\newtheorem{proposition}[theorem]{Proposition}
\newtheorem{lemma}[theorem]{Lemma}
\theoremstyle{remark}

\newcommand{\Q}{\mathbb Q}
\newcommand{\Z}{\mathbb Z}
\newcommand{\R}{\mathbb R}
\newcommand{\C}{\mathbb C}
\newcommand{\E}{\mathbb E}
\newcommand{\dd}{\mathrm d}
\newcommand{\eps}{\varepsilon}
\newcommand{\LL}{\mathcal L}
\newcommand{\V}{\mathcal V}
\newcommand{\MM}{\mathscr M}
\newcommand{\D}{\mathcal D}
\DeclareMathOperator{\sech}{sech}
\DeclareMathOperator{\Res}{Res}

\usepackage{bookmark}
\newcommand{\T}{\mathbb T}
\newcommand{\N}{\mathbb N}

\newcommand{\ii}{\mathrm i}

\DeclareMathOperator{\Cl}{Cl_2}

\hypersetup{bookmarksnumbered=true,bookmarksopen=true,bookmarksopenlevel=1}

\title[The strong Chinburg conjecture]{The strong Chinburg conjecture}
\author[X. Guo]{Xuejun Guo}
\address{School of Mathematics, Nanjing University, Nanjing 210093,
People's Republic of China}
\email{guoxj@nju.edu.cn}

\author[Z. Tao]{Zhengyu Tao}
\address{School of Mathematics, Hefei University of Technology,
Hefei 230009, People's Republic of China}
\email{taozhy@hfut.edu.cn}
\date{}
\subjclass[2020]{Primary 11R06. Secondary 11M06, 11R11, 42A38}
\keywords{Chinburg's conjecture, Mahler measure, quadratic Dirichlet
$L$-functions, cyclotomic resultants, Mellin transforms, simultaneous
approximation by algebraic integers}

\makeatletter
\AtBeginDocument{{\small\check@mathfonts}}
\makeatother

\begin{document}
\begin{abstract}
Let $\chi$ be the primitive quadratic character of a negative
fundamental discriminant. For every positive integer $k$ we prove
that the logarithmic Mahler measure of some polynomial in $2k$
variables with integer coefficients is a positive integral multiple
of $(-1)^{k-1}L'(\chi,1-2k)$. This proves the strong Chinburg
conjecture. For $k\ge2$ we characterize a Mellin integral up to scale by
positivity and its behaviour under dilations. In two variables we
give a criterion under which the measure depends only on the
zeros and poles of the quotient of the two extreme coefficients
in one variable. By varying two points on the unit circle with the
embedding of a CM field we cancel the contributions of auxiliary
characters on taking the norm.
We use central nonvanishing for auxiliary quadratic characters
without any nonvanishing assumption on $L(\chi,1/2)$.
\end{abstract}
\maketitle

\section{Introduction}\label{sec:intro}

The logarithmic Mahler measure of a nonzero polynomial
$P\in\C[x_1,\ldots,x_d]$ is defined by
\[
 m(P)=\frac{1}{(2\pi)^d}\int_{[0,2\pi]^d}
 \log|P(e^{it_1},\ldots,e^{it_d})|\,\dd t_1\cdots\dd t_d.
\]
An early example, due to Smyth \cite[Appendix]{Boyd}, is
\[
 m(1+x+y)=\frac{3\sqrt3}{4\pi}L(\chi_{-3},2)=L'(\chi_{-3},-1).
\]
Here and below $\chi=\chi_{-f}=\bigl(\frac{-f}{\cdot}\bigr)$ denotes
the primitive quadratic character of a negative fundamental
discriminant $-f$. For each $k\ge1$, can one obtain a nonzero rational
multiple of
$L'(\chi,1-2k)$ from an integral polynomial in $2k$ variables?
This is the strong form of a question of Chinburg \cite{Ch}
(see \cite[Conjecture~1.1]{GT}).

\begin{theorem}\label{thm:main}
For every negative fundamental discriminant $-f$ and every integer
$k\geq1$, there exist a nonzero polynomial
$P\in\Z[x_1,\ldots,x_{2k}]$ and an integer $A>0$ such that
\begin{equation}\label{main}
 m(P)=A\,(-1)^{k-1}L'(\chi_{-f},1-2k).
\end{equation}
The polynomial can be chosen to have positive degree in each variable.
\end{theorem}

The sign in \eqref{main} follows from the functional equation. Indeed,
$(f/\pi)^{(s+1)/2}\Gamma((s+1)/2)L(\chi,s)$ is invariant under
$s\mapsto1-s$ since the Gauss sum is $\ii\sqrt f$.
Comparing the values at $1-2k$ and $2k$ gives
\begin{equation}\label{target}
 D_{f,k}:=(-1)^{k-1}L'(\chi,1-2k)
 =\frac{(2k-1)!\, f^{2k-1/2}}{2^{2k}\pi^{2k-1}}L(\chi,2k)>0.
\end{equation}

In the weak form of the conjecture one allows a rational function over $\Q$
and puts $m(P/Q)=m(P)-m(Q)$. We proved this form in
\cite[Theorem~1.2]{GT}. Even when one has a polynomial over $\Q$,
clearing its denominators presents a difficulty. For instance,
the polynomial $R_f\in\Q[x,y]$ of \cite[Theorem~1.3]{GT} satisfies
\[
                  m(NR_f)=4w_fD_{f,1}+\log N\qquad(N\in\Z_{>0}),
\]
where $w_f$ is the number of roots of unity in $\Q(\sqrt{-f})$.
The extra term $\log N$ survives. For other results in two
variables see Bertin and Mehrabdollahei \cite{BM} and Hokken,
Mehrabdollahei and Ringeling \cite{HMR}. For families in arbitrarily
many variables see Lal\'in \cite{La}.

Rational coefficients in a \emph{sum of measures} are easier to
handle, provided they are nonnegative. Let $\MM_k$ be the cone
of finite nonnegative rational combinations of measures of nonzero
integral polynomials in at most $2k$ variables.
Then Theorem~\ref{thm:main} is equivalent to
\begin{equation}\label{goal}
                         D_{f,k}\in\MM_k.
\end{equation}
Indeed, if $D_{f,k}=\sum_i b_i m(P_i)$ with $b_i\in\Q_{\ge0}$, a
common denominator $A$ gives $m(\prod_i P_i^{A b_i})=A D_{f,k}$.
Any missing variable $x_j$ can be introduced by multiplication by
$1+x_j$, of measure zero. Conversely, \eqref{main} implies \eqref{goal}.

The proof divides naturally according as $k\ge2$ or $k=1$.
In Section~\ref{sec:kernels} we express $D_{f,k}$ as a Mellin
integral. Each extra pair of variables supplies a factor
$\tanh(au)-\tanh(bu)$ with $a>b\ge0$. The two intervals
$[a-\epsilon,a]$ and $[a,a+\epsilon]$ give positive factors on
the positive real axis but opposite residues at a pole of
$\tanh(au)$ where the other terms are regular. Thus we can
prescribe the highest polar terms at arbitrarily small cost in the
integral. For the remaining terms a separation argument reduces
\eqref{goal} to the uniqueness of a positive functional with a
prescribed scaling law.

In two variables we have no such pair to spare. Our starting
point is Jensen's formula. If $h_0,h_1$ are monic with all roots
on the unit circle, then
\[
 m(h_0(x)+yh_1(x))=\int_0^1\log^+
 \left|\frac{h_0(e^{2\pi\ii s})}{h_1(e^{2\pi\ii s})}\right|\,\dd s,
 \qquad \log^+t=\max(0,\log t).
\]
In Proposition~\ref{two:formula} we find a class of polynomials
of higher degree in $y$ for which, once two points on the circle
are fixed, the measure still depends only on the quotient of
the constant and leading coefficients. This leaves the intermediate
coefficients at our disposal.

A second freedom comes from working over a CM field $E$. The norm
of a nonzero $Q\in\mathcal O_E[x,y]$ has integer coefficients and its
measure is the sum of the measures of the conjugates. We mark three
points on the circle and let the pair entering the formula vary
with the embedding. The unwanted character contributions then
cancel under just two linear conditions, \eqref{fr:cost}.
Theorem~\ref{thm:rows} separates the two parts of this argument.
In Section~\ref{sec:construction} we prescribe the quotients at
all embeddings, starting from four step functions in
Appendix~\ref{sec:four-rows}. In Section~\ref{sec:realization}
we prove the theorem by realizing the prescribed data
simultaneously over $\mathcal O_E$.

For $k\ge2$ the Euler product and Dirichlet's nonvanishing
theorem at $1$ suffice to control the zeros of the $L$-functions. In two variables even a simple positivity
argument would run into the question whether $L(\chi,1/2)$ can
vanish (Subsection~\ref{sec:logsine}). We use the location of the
zeros in the open critical strip \cite{Alp,LeanGRH,Suth} and
the theorem of O'Neill, Kirkby, Astra and Fable on central
nonvanishing with prescribed local conditions \cite[Theorem~2]{OKAF}. We apply the latter to auxiliary
characters only. In the last step of Lemma~\ref{iso:twists} we
need $16$ simultaneous nonvanishings, which explains the threshold
$15/16$. For $\chi$ itself a different argument applies.
The two terms in \eqref{eq:posratio} need only be positive
in sum. At the one point where the $L$-value may vanish,
the first term is strictly positive by \eqref{eq:budget}.

\section{The higher-dimensional case}\label{sec:kernels}

Put $n=k-1\ge1$. We shall represent both $D_{f,k}$ and a family
of Mahler measures by the same integral. The problem of keeping
the coefficients in \eqref{goal} positive will then lead to a
uniqueness theorem for this integral.

\subsection{Mellin integrals and Mahler measures}
For a bounded measurable $K$ on $(0,\infty)$ with $K(u)=\alpha u^n+O(u^{n+2})$
at zero put
\begin{equation}\label{integral}
 \LL_n(K)=\int_0^\infty(\alpha u^n-K(u))\frac{\dd u}{u^{n+2}},
 \qquad \LL_n(K(\delta\,\cdot))=\delta^{n+1}\LL_n(K)\quad(\delta>0).
\end{equation}
Both convergence and the scaling law are immediate.
Writing $q=e^{-2u}$, we use the kernels
\[
 T_a=\tanh(au)=\frac{1-q^a}{1+q^a},\quad
 S_a=\sech(au)=\frac{2q^{a/2}}{1+q^a},\quad
 H_{d,c}=\frac{\sum_{j=1}^{d-1}q^{jc}}{1+q^{cd}},
\]
where $a\in\R$, $d\ge2$ is integral and $c>0$. Given rational $a_i>b_i\ge0$, put
\begin{equation}\label{box}
 X=\prod_{i=1}^n(T_{a_i}-T_{b_i}),\qquad
 \lambda=\prod_{i=1}^n(a_i-b_i).
\end{equation}

\begin{lemma}\label{lem:jensen}
For every $X$ in \eqref{box} and rational $c>0$,
$\LL_n(X),\LL_n(S_c X),\LL_n(H_{d,c}X)$ are positive and belong to $\MM_k$.
\end{lemma}

\begin{proof}
The quotient $(T_a-T_b)/((a-b)u)$ is the average of $\sech^2(tu)$
over $[b,a]$. This and the bound $0<H_{d,c}(u)\le(d-1)/2$,
obtained by pairing terms in the numerator, give positivity.
By \eqref{integral} and $S_c=2H_{2,c/2}$ we need only treat $X$
and $H_{d,c}X$ with integral parameters. Put
\[
 B=\prod_{i=1}^n(1-z_i)^{a_i}(1+y_i)^{b_i},\qquad
 C=\prod_{i=1}^n(1-y_i)^{a_i}(1+z_i)^{b_i}.
\]
We claim that
\begin{align*}
 m(B+wC)&=\LL_n(X)/(2\lambda),\\
 m\left(\Res_t\left(\frac{t^d-1}{t-1},(1-x)^{cd}B+
               w(1-tx)^{cd}C\right)\right)&=\LL_n(H_{d,c}X)/\lambda.
\end{align*}
Both polynomials are integral in at most $2k$ variables.

Take the variables independent and uniform on the unit circle.
For $U+wV=B+wC$ or any one factor of the resultant,
$m(U)=m(V)=0$. Jensen's formula with $Z=\log|V/U|$ gives
\[
 m(U+wV)=\E\max(\log|U|,\log|V|)
 =\tfrac12\E|Z|=\tfrac12\int_0^\infty
 (1-\E\cos(2uZ/\pi))\frac{\dd u}{u^2},
\]
by Tonelli and $\int_0^\infty (1-\cos v)\,\dd v/v^2=\pi/2$.
For $Y(y)=a\log|1-y|-b\log|1+y|$ and $t=2u/\pi$, the beta integral
and reflection formula give
\[
 \E e^{itY(y)}=\frac{2^{i(a-b)t}}{\pi}
 \frac{\Gamma((1+iat)/2)\Gamma((1-ibt)/2)}{\Gamma(1+i(a-b)t/2)},
 \qquad |\E e^{itY(y)}|^2=\frac{T_a-T_b}{(a-b)u}.
\]
The sum of the $n$ independent differences $Y(y_i)-Y(z_i)$,
using $a_i,b_i$ for $a,b$, is $\log|C/B|$. Thus its characteristic
function is $X/(\lambda u^n)$, giving the first formula.

The factor belonging to $e^{2i\alpha}$, $\alpha=\pi j/d$, $0<j<d$,
adds $cd\log|W(x)|$ to $Z$, where
\[
 W(x)=e^{-i\alpha}\frac{1-e^{2i\alpha}x}{1-x}
     =\cos\alpha-i\sin\alpha\,\frac{1+x}{1-x}.
\]
This maps the disk into the lower half-plane, with real boundary
values away from $1$. For $s=icdt$ the principal powers $(iW)^s,(-i\overline W)^s$
are bounded by $e^{\pi|\Im s|/2}$ and harmonic in the disk.
The mean value property at zero and bounded convergence on
passing to the boundary give $\cos(\pi s/2)\E|W|^s=\cos(s(\pi/2-\alpha))$.
Thus the extra factors in the characteristic functions sum to
$\sum_{j=1}^{d-1}\cosh((d-2j)cu)/\cosh(dcu)=2H_{d,c}$, with limit
$d-1$ at zero. Adding the measures gives the second formula.
\end{proof}

\begin{lemma}\label{lem:chi}
There is an $R\in\Q(q)$, bounded at $0,\infty$, with
$R(1/q)=(-1)^nR(q)$, vanishing to order at least $n$ at $1$
and satisfying $\LL_n(R)=D_{f,k}$. All its poles are roots of
unity of even order, with multiplicities at most $n+1$.
\end{lemma}

\begin{proof}
Put $a(j)=(-1)^{j-1}\chi(j)$ and $h=f/(f,2)$.
Then $a(j+h)=-a(j)$, immediately for odd $f$.
For even $f$ we have $4\mid f$ and
primitivity gives $\chi(1+h)=-1$ since $1+h$ generates the kernel
of reduction of units modulo $f$ to units modulo $h$. For odd $j$
use $j(1+h)\equiv j+h\bmod f$, and for even $j$ both sides vanish.
Since $a(h)=0$ and $a(h-j)=a(j)$ by oddness,
\[
 Z(q)=\sum_{j\ge1}a(j)q^j
   =\frac{\sum_{j=1}^h a(j)q^j}{1+q^h}=Z(1/q).
\]
With $C_f=1-2^{2k}\chi(2)\ne0$ and $(\D F)(q)=F(q^2)$ take
\[
 R_0=\frac{k!}{2^k C_f}\left(q\frac{\dd}{\dd q}\right)^n Z,\qquad
 R=\prod_{\substack{0\le j<n\\ j\equiv n\ (2)}}
       \frac{\D-2^j}{2^k-2^j}\,R_0.
\]
Differentiation reverses inversion parity, and $\D-2^j$ removes
the term in $u^j$. This gives the vanishing at $1$. Each derivative raises pole multiplicities by at most one, and
taking square roots doubles the even orders without changing multiplicities.
For $\Re s$ large, integrating termwise and subtracting twice
the even terms gives
\[
 \int_0^\infty R_0(e^{-2u})u^{s-1}\,\dd u
 =\frac{k!}{2^k C_f}\,2^{-s}\Gamma(s)
       (1-2^{1+n-s}\chi(2))L(\chi,s-n).
\]
Passage to $R$ introduces factors $(2^{-s}-2^j)/(2^k-2^j)$, all one
at $s=-k$. There the trivial zero cancels the pole of $\Gamma(s)$,
giving $(-1)^kL'(\chi,1-2k)$. Since $R(e^{-2u})$ decays exponentially,
subtracting its leading term $\alpha u^n$ on $(0,1)$ and adding
$\alpha/(s+n)$ continues the integral to $\Re s>-n-2$. At $s=-k$
the added term equals $-\int_1^\infty\alpha\,\dd u/u^2$, so the
value is $-\LL_n(R)$.
\end{proof}

\subsection{The positive cone}
We use $H_{d,c}X$ to prescribe the highest polar parts. For the
others we shall work in $\V_n=\operatorname{span}_{\Q}\{X,S_c X\}$,
with $X$ as in \eqref{box} and $c\in\Q_{>0}$.

For $l>2$ and $\zeta_l=e^{2\pi i/l}$ recall the cotangent basis
of the purely imaginary subspace of $\Q(\zeta_l)$,
\begin{equation}\label{cot}
 c_l(b)=\frac{1+\zeta_l^b}{1-\zeta_l^b}=i\cot(\pi b/l),
 \qquad b\in(\Z/l\Z)^\times/\{\pm1\}.
\end{equation}
Indeed for every odd character $\psi$ modulo $l$, the partial
fraction expansion of the cotangent gives
$\sum_{b\in(\Z/l\Z)^\times}\psi(b)c_l(b)=2ilL(\psi,1)/\pi\ne0$
by Dirichlet's theorem, also for imprimitive $\psi$. Extend the
coefficients of a rational relation oddly to the units and apply
all Galois automorphisms $\zeta_l\mapsto\zeta_l^v$. Fourier inversion
in $v$ forces every odd Fourier coefficient to vanish. This proves
independence, hence the assertion by dimension.

\begin{lemma}\label{lem:span}
If $R\in\Q(q)$ is bounded at $0,\infty$, has inversion parity
$(-1)^n$, vanishes to order at least $n$ at $1$, and has poles
only at roots of unity of even order with multiplicities at most
$n$, then $R\in\V_n$. For multiplicities less than $n$, products
$X$ alone suffice.
\end{lemma}
\begin{proof}
Work at $\rho=e^{\pi i/d}$ in decreasing order of $d>1$.
In the coordinate $q=\rho e^v$, inversion replaces $(\rho,v)$ by
$(\bar\rho,-v)$, so the coefficient of $v^{-j}$ lies in the
$(-1)^{n+j}$-eigenspace of conjugation in $\Q(\rho)$. Match the
coefficients in decreasing order of $j$. This takes care of the
conjugate poles as well.

The values $T_a(\rho)=c_{2d}(d+a)$ for
$a\in I_d=\{1\le a<d:(d+a,2d)=1\}$ form an imaginary basis.
For $1\le j<n$ fix $b\in I_d$ and use $T_d^j T_b^{n-j-1} T_a$.
Indeed $T_d\sim-2/(dv)$, and multiplication by
$(-2/d)^jT_b(\rho)^{n-j-1}$ carries that basis onto a basis of
the required eigenspace. For $j=n$ and even $d$ use
$S_d T_d^{n-1}T_a$, since $S_d\sim-2i/(dv)$. For $j=n$ and
odd $d$ use $S_{2a}T_d^n$ for $1\le a<d/2$, $(a,d)=1$. Here
\[
 2iS_{2a}(\rho)=2i\sec(\pi a/d)=c_{4d}(d-2a)+c_{4d}(d+2a).
\]
The indices are distinct units between $0$ and $2d$, so these
$\varphi(d)/2$ secants form a real basis by \eqref{cot}.

The products preserve parity and vanishing at $1$. Any new
poles have smaller order as roots of unity. Their multiplicities
are at most $n$ for $j=n$, and at most $\max(j,n-j)<n$ otherwise,
since the other denominator exponents have parity opposite to $d$,
giving zero sets disjoint from that of $1+q^d$. Once only $-1$
remains, multiplying by $(1+q)^n$ gives a polynomial of degree
at most $n$ divisible by $(1-q)^n$. Thus the remainder is a
rational multiple of $T_1^n$.
\end{proof}

We shall prove the following proposition in Subsection~\ref{sec:base}.

\begin{proposition}\label{prop:unique}
Every $\Q$-linear $\Lambda:\V_n\to\R$ satisfying
\begin{equation}\label{positive}
 \Lambda(X)\ge0,\quad \Lambda(S_cX)\ge0,\quad
 \Lambda(F(\delta\,\cdot))=\delta^{n+1}\Lambda(F)
 \qquad(F\in\V_n,\ c,\delta\in\Q_{>0})
\end{equation}
for all $X$ in \eqref{box} is a nonnegative multiple of $\LL_n$.
\end{proposition}

\begin{lemma}\label{lem:cone}
If $K\in\V_n$ and $\LL_n(K)>0$, then $\LL_n(K)\in\MM_k$.
\end{lemma}
\begin{proof}
Write $U\preceq V$ if $V-U$ is a nonnegative rational combination
of $X$, $S_cX$ and the dilation relations
$\pm(F(\delta\,\cdot)-\delta^{n+1}F)$ of \eqref{positive}.
Then $e=T_1^n$ is an order unit, meaning $-Ne\preceq U\preceq Ne$
for some $N$ for each $U\in\V_n$. Indeed, enlarging all intervals
to $[0,L]$ gives $X\preceq T_L^n\preceq L^{n+1}e$.
For $S_aX$ use the addition formulas
\begin{equation}\label{addS}
 S_aT_{a/2}=T_a-T_{a/2},\qquad
 S_aT_b\pm S_bT_a=(S_a+S_b)T_{(b\pm a)/2}.
\end{equation}
Suppressing $n-1$ common differences, put $b'=2b+a$.
For $b\ge a/2$ the minus sign gives
\[
 S_aT_{b'}=S_aT_b+S_{b'}(T_a+T_b)
 \preceq S_aT_b+2(T_{b'}-T_{b'/2}),
\]
since $a,b\le b'/2$. Iterating from $b=a/2$ bounds $S_a$ times
any difference by a sum of differences, proving the claim.

If $0\not\preceq K$, separate $K$ algebraically. On $\Q e$ put
$\Lambda(re)=r$, positive by Lemma~\ref{lem:jensen} and scaling.
To extend a positive map from $W\supseteq\Q e$ to $W+\Q y$,
$y\notin W$, the exact constraints on $\Lambda(y)$ are
\[
 \sup_{w\in W,\, w\preceq y}\Lambda(w)
 \le \Lambda(y)\le \inf_{w\in W,\,y\preceq w}\Lambda(w),
\]
by considering $0\preceq w+ty$ for either sign of $t$. Positivity
orders the bounds and the order unit makes them finite. Take $K$
first, choosing the lower endpoint, which is nonpositive since
$re\preceq K$ is impossible for $r>0$. If $K\in\Q e$ its value is
already negative. Exhausting the countable space gives
\eqref{positive} with $\Lambda(K)\le0$, contradicting
Proposition~\ref{prop:unique} since $\Lambda(e)=1$. Thus
$0\preceq K$, and applying $\LL_n$ gives the result by
\eqref{integral} and Lemma~\ref{lem:jensen}.
\end{proof}

\begin{proof}[Proof of \eqref{goal} for $k\ge2$ assuming Proposition~\ref{prop:unique}]
For $R$ in Lemma~\ref{lem:chi}, the coefficient of $v^{-n-1}$ at
$q=\rho e^v$ is purely imaginary, hence zero at $\rho=-1$.
At $\rho=e^{\pi i/d}$, $d>1$, take $G_{d,c}=H_{d,c}T_d^n$ for
positive representatives $c$ of the units modulo $2d$ up to sign.
Since $(\rho^c)^d=-1$, the corresponding coefficients
\[
 -\frac1{cd}\left(-\frac2d\right)^n\frac{1+\rho^c}{1-\rho^c}
\]
form a basis by \eqref{cot}. All poles of $G_{d,c}$ of multiplicity
$n+1$ lie at $q^d=-1$. Descending on $d$ therefore gives a finite
sum $\sum r_{d,c}G_{d,c}$ matching the polar terms of order $n+1$,
with $r_{d,c}\in\Q$. Indeed all roots of $q^d=-1$ other than
the conjugates of $\rho$ have smaller order.

To make the coefficients positive put $\eps=1/(2N)$ with
$N\in\Z_{>0}$. Replace each nonzero term $r_{d,c}G_{d,c}$ by
\[
 |r_{d,c}| H_{d,c}(T_d-T_{d-\eps})^{n-1}
  \begin{cases}T_d-T_{d-\eps},& r_{d,c}>0,\\
                 T_{d+\eps}-T_d,& r_{d,c}<0.
  \end{cases}
\]
Call the sum $B_\eps$. The shifted tangents are regular at the
zeros of $1+q^{cd}$ since $(d\pm\eps)/(cd)$ is not a ratio of
odd integers. Thus the highest polar terms are unchanged. Elsewhere
even a common pole of the shifted tangents has multiplicity at most $n$.

Moreover $\LL_n(B_\eps)=O(\eps^n)$. After division by $\eps^n u^n$
each kernel is $H_{d,c}$ times $n$ averages of $\sech^2(tu)$
over bounded intervals. Its difference from the value at zero is
$O(\min(u^2,1))$ uniformly in $\eps$, giving the estimate by
\eqref{integral}. Hence $\LL_n(R-B_\eps)>0$ for large $N$.
Dilation by $2N$ clears fractional powers and preserves parity,
vanishing at $1$ and the pole bounds, since the power map is locally
invertible at each root of unity and all new denominator factors
are of the form $1+q^m$ with $m$ a positive integer. Thus Lemmas~\ref{lem:span}
and~\ref{lem:cone} and scaling give $\LL_n(R-B_\eps)\in\MM_k$.
Adding $\LL_n(B_\eps)$ by Lemma~\ref{lem:jensen} proves \eqref{goal}.
\end{proof}

\subsection{Uniqueness of the Mellin functional}\label{sec:base}

By the order unit argument we can normalize $\Lambda(T_1^n)=1$
unless $\Lambda=0$. We prove $\Lambda=\Lambda_0:=\LL_n/\LL_n(T_1^n)$.
The induction will use the following estimate, also needed in one
of the two initial cases.

\begin{lemma}\label{lem:small}
For $n\ge2$, $F\in\V_{n-1}$ and rational $0<\eps\le1$ one has
$\Lambda(T_\eps F)=O_F(\eps)$.
\end{lemma}
\begin{proof}
The function $Y(\mathbf a)=\Lambda(T_{a_1}\cdots T_{a_n})$
is nondecreasing in each positive rational coordinate. On
$[1/4,1]^n$ it is Lipschitz, since two tuples at sup distance $h$
are each bounded by $1+4h$ times the other and $Y\le1$ there.
Use the identity
\begin{equation}\label{addT}
 2T_aT_b=T_{(a+b)/2}(T_a+T_b)-T_{(a-b)/2}(T_a-T_b).
\end{equation}
For $a=1$, $b=\eps\le1/2$, both intermediate slopes are in
$[1/4,r]$, $r=3/4$. Thus for rational $\mathbf z\in[1/4,1]^{n-2}$ we have
$Y(\eps,1,\mathbf z)\le O(\eps)+Y(\eps,r,\mathbf z)$, using
the Lipschitz bound on the terms containing $T_1$ and monotonicity
on those containing $T_\eps$. Replacing all $n-1$ unit slopes successively gives
\[
 y(\eps):=Y(\eps,1,\ldots,1)\le C\eps+r^{n+1}y(\eps/r).
\]
Divide by $\eps$ and iterate with ratio $r^n<1$ up to an argument
in $(1/2,1]$, where $y\le1$. Thus $y(\eps)=O(\eps)$.
Scaling and monotonicity cover all products of differences.
For an extra factor $S_d$ apply the comparison after \eqref{addS}
to one of the $n-1$ differences.
\end{proof}

\smallskip\noindent\emph{The two initial cases.}
Set $r=n+1\in\{2,3\}$. By homogeneity we need to determine
\[
 F(t)=
 \begin{cases}
  \Lambda(S_1T_t),&r=2,\\
  \Lambda(T_1T_t),&r=3
 \end{cases}
 \qquad(t\in\Q).
\]
Indeed, for $r=2$ we already know $\Lambda(T_b)=b^2$ for $b>0$.
For $r=3$ the passage from products $T_aT_b$ to all of $\V_2$
will follow from a simple pole argument below.

Extend $F$ to an odd nondecreasing function on $\R$, possible by
\eqref{positive}, and put $H(t)=F(t)$, $K(t)=t^rF(1/t)$ for
$0<t<1$. For $r=3$, $F(1)=1$ and symmetry gives $F(t)=t^3F(1/t)$
for rational $t>0$. Thus $F(t)\le F(s)\le(s/t)^3F(t)$ for
$0<t<s$ rational. This gives continuity on $(0,\infty)$, hence
$H=K$ everywhere. By
Lemma~\ref{lem:small}, $F(t)=O(t)$ near zero, so the same
inequality for $t<s\le2t$ gives $F(s)-F(t)\ll s-t$. For $s>2t$
use $F(s)=O(s)$ on $[0,1]$. Thus $F$ is Lipschitz there.

For both cases put
\[
 A=\frac{1+t}{2},\quad B=\frac{1-t}{2},\quad C=\frac{t}{A},\quad
 D=\frac{t}{B},\quad E=\frac{B}{t}.
\]
The maps $C,D,E$ on $(0,1),(0,1/3),(1/3,1)$ respectively run
over $(0,1)$, with inverses and absolute differentials
\begin{equation}\label{inverse}
 t=\frac{s}{2-s},\quad\frac{s}{2+s},\quad\frac1{1+2s},
 \qquad |\dd t|=\frac{2\,\dd s}{x_i^2},\qquad
 (x_1,x_2,x_3)=(2-s,2+s,1+2s).
\end{equation}
In particular $A,B,t$ on these branches equal $1/x_i$.
The same three changes of variable will control both initial
cases. Define
\[
 P=H(A)+A^r K(C),\qquad
 Q=H(B)+(-1)^r\begin{cases}
 B^rK(D),&t<1/3,\\
 t^rH(E),&t>1/3 .
 \end{cases}
\]
The addition laws \eqref{addS} and \eqref{addT} for $a=1$, $b=t$
give respectively
\begin{equation}\label{branches}
 \begin{array}{lll}
 r=2:& P=H+K,\quad Q=K-H,& F(1/2)=3/4,\\
 r=3:& P-Q=2H,& H=K.
 \end{array}
\end{equation}
For example, in the first case the term $t^2F(A/t)$ becomes
$A^2 K(C)$, while $t^2F(B/t)$ changes form when $B=t$.
The equations hold first for rational $t\ne1/3$, then almost everywhere
by passage to limits, since all argument maps are injective and
the discontinuities are countable.

\begin{lemma}\label{lem:lip}
For $r=2$, $H,K$ extend to Lipschitz functions on $[0,1]$ with
$H(0)=0$, $K(0)=1$ and $H(1)=K(1)=F(1)$.
\end{lemma}
\begin{proof}
Both functions have bounded variation away from zero, and $H$
is bounded and monotone. On $(\eta,2/3)$ let $M_\eta,V_\eta$ denote the
essential supremum and distributional variation of $K$. On
$(\eta,1/4)$ we have $t<D<2/3$ and $B^2\le1/4$. Thus $K=H+Q$
gives $M_\eta\le O(1)+M_\eta/4$, then $V_\eta\le O(1)+V_\eta/4$
by the product rule and monotonicity of $D$. The possible jump
at $1/4$ is bounded by the preceding supremum estimate, and the
variation on $(1/4,2/3)$ is fixed. Both bounds are independent of $\eta\downarrow0$.

Put $p=\dd H\ge0$, $\nu=\dd K$ on $(0,1)$. Taking traces of $Q$
at $1$ and $P-Q$ at $0$ gives
\[
 K(1-)-H(1-)=2H(0+)=p\{1/2\}.
\]
For each branch $M$ above, $\mu(M)$ denotes the image under $M^{-1}$
of $|(M^{-1})'|\,\dd\mu$ on the open range, extended by zero.
Thus densities are composed with $M$, and $\dd(H\circ M)=M'p(M)$
on the branch. Differentiating \eqref{branches} gives
\[
 \begin{aligned}
 2(p+\nu)&=p(A)+\nu(C)+O(1)\,\dd t,\\
 2(\nu-p)&=-p(B)+\nu(D)-p(E)-\tfrac29 p\{1/2\}\delta_{1/3}+O(1)\,\dd t .
 \end{aligned}
\]
Here $2A^2 C'=2B^2D'=-2t^2E'=1$, and the switched term has
traces $K(1-)/9,H(1-)/9$ at $1/3$.

The purpose of working with measures here is to rule out a
singular part before using a quadratic energy estimate.
Since $K(t)/t^2$ is nonincreasing, $\nu\le 2K(t)\,\dd t/t$.
Use this upper bound on $C\ge\eta$ when estimating $p$, retaining
all of $|\nu|(C)$ for $|\nu|$. Subtraction and addition then yield
$(p,|\nu|)\le L(p,|\nu|)+O_\eta(1)(1,1)\,\dd t$, where
\[
 R=a(A)+a(B)+b(D)+a(E)+\tfrac29 a\{1/2\}\delta_{1/3},
 \qquad L(a,b)=\tfrac14(R+\mathbf1_{C<\eta}b(C),R+b(C)).
\]

For small $\eta$ this positive operator strictly contracts
$\int W\,\dd a+\int\dd b$ with $W(s)=(59-21s)/20$.
For a unit atom of $a$ at $s$, twice the output mass is at most
\[
 W(|2s-1|)+1+\frac{W(1/z)+1}{z^2},\qquad z=1+2s,
\]
by \eqref{inverse}. At $s=1/2$ the absent affine branches more than
cover the extra atom contributing $(W(1/3)+1)/9$.
Subtracting the displayed bound from $2W(s)$ gives a concave function on
each half interval, since $(79z^{-2}-21z^{-3})/20$ is convex
for $z\ge1$. Its values at $0,1/2,1$ are $1/10,7/160,1/2$.
For a unit atom of $b$ the corresponding upper bound is
\[
 \frac{1+W(0)\mathbf1_{s<\eta}}{(2-s)^2}
       +\frac{1+W(0)}{(2+s)^2},
\]
at most $1+79/80$ for $s\ge\eta$, and tending to $79/40$ at
zero. Both estimates give a uniform contraction.

On densities $L(1,1)\le(1,1)$ with first component $3/4$ on
$(1/2,1)$. Both components contain $a(A)/4$ with $A>1/2$,
so $L^2(1,1)\le(15/16)(1,1)$ almost everywhere. On iteration the
initial measures therefore disappear in mass and the error densities
sum to a bounded density. This proves Lipschitz regularity, including
the given interior values by monotonicity of $H$ and $K(t)/t^2$.
The trace identities and monotonicity of $F$ yield $H(0)=0$ and
$K(1)=H(1)=F(1)$, while $P=H+K$ gives $K(0)=3/4+K(0)/4$.
\end{proof}

\smallskip\noindent\emph{A common energy estimate.}
Subtract from $H,K$ the solutions belonging to $\Lambda_0$,
calling the differences $h,\ell$. Write $p_*,q_*$ for the
corresponding differences of $P,Q$. In both cases $h(0)=\ell(0)=0$
and $h(1)=\ell(1)$. For $r=2$ also $h(1/2)=0$, whereas for
$r=3$ we have $h=\ell$ and $h(1)=0$.

Use weights $(w(t),v)=(1,1)$ for $r=2$ and $(4-2t,3)$ for $r=3$.
On the affine branches the derivatives of $h(A),h(B)$ are
$h'(A)/2,-h'(B)/2$, respectively.
On each of the other three branches the derivative of the
remaining term, up to sign, is
\[
 \tfrac12 x_i^{2-r}\left(g_i'-r\frac{x_i'}{x_i}g_i\right),
 \qquad (g_1,g_2,g_3)=(\ell,\ell,h),
\]
at $s=C,D,E$, respectively, by \eqref{inverse}. Thus
$(a+b)^2\le2(a^2+b^2)$ followed by substitution gives
\begin{equation}\label{energy}
 \int_0^1(w (p_*')^2+v (q_*')^2)\,\dd t\le
 \int_0^1 w_0 h'^2\,\dd s+
 \sum_{i=1}^3\int_0^1 W_i(x_i)
            \left(g_i'-r\frac{x_i'}{x_i}g_i\right)^2\dd s,
\end{equation}
where $w_0(s)=v$ for $s<1/2$ and $w(2s-1)$ otherwise, and
$(W_1,W_2,W_3)(x)=x^{2-2r}(w(2/x-1),v,v)$.

These weights have the form $W(x)=x^{2-2r}(a+b/x)$ with
$W''\ge0$ on the relevant intervals. In particular, for $r=3$
we have $W_1''(x)=120(x-1)x^{-7}$. For each affine $x=x_i$,
integration by parts gives
\[
 \int_0^1 W(x)\left(g'-r\frac{x'}xg\right)^2\dd s
 \le \int_0^1 W(x)g'^2\,\dd s-r\left[\frac{x'}x W(x)g^2\right]_0^1,
\]
since the omitted integral has density
$r(x')^2(W'/x+(r-1)W/x^2)g^2=-r(x')^2W''g^2/(2(2r-1))$.

For $r=2$, \eqref{branches} makes the left integrand in
\eqref{energy} equal to $2(h'^2+\ell'^2)$. The three boundary
terms at $1$ sum to $(2-2/27-4/27)h(1)^2$. Hence
\[
 \int_0^1\big((1-x_3^{-2})h'^2+
       (2-x_1^{-2}-x_2^{-2})\ell'^2\big)\,\dd s\le\tfrac{16}9 h(1)^2.
\]
The first weight is at least $3/4$ on $[1/2,1]$, the second
at least $8/9$ throughout. Since $h(1/2)=\ell(0)=0$,
Cauchy--Schwarz bounds the integral below by
$(3/2+8/9)h(1)^2$. Thus $h(1)=0$, and positivity of both weights
almost everywhere gives $h=\ell=0$. By homogeneity this settles $n=1$.

For $r=3$ the boundary terms vanish and $p_*'-q_*'=2h'$.
Hence Cauchy--Schwarz gives $w(p_*')^2+v(q_*')^2\ge4wv h'^2/(w+v)$.
We obtain $\int_0^1\Delta(s)h'(s)^2\,\dd s\le0$, where
\[
 \Delta(s)=12-\frac{36}{7-2s}-w_0(s)-\sum_{i=1}^3 W_i(x_i(s)).
\]
This function is concave on each half interval. Its values at
$0,1/2,1$ are respectively
$47/112$, $2-160/243-48/625-3/16$, $4/5-6/81$, all greater than
$2/5$, and its left limit at $1/2$ is larger by one. Thus again
$h=\ell=0$. We have determined $\Lambda$ on all $T_aT_b$ by homogeneity.

\smallskip\noindent\emph{Reduction to simple poles and induction.}
For every $n\ge2$ it suffices to prove $\Lambda=c\LL_n$
on rational functions in $\V_n$ with only simple poles at roots
of unity of even order. Indeed, in $HT_{a_1}\cdots T_{a_n}$,
$H=1$ or $S_d$, choose the slopes $a_i$ and, when present, $d$
of distinct $2$-adic valuations. After a dilation making all slopes
integral and $d$ even, the denominators have disjoint zero sets.
Keeping $H$ fixed, we can squeeze any positive rational tuple between
such tuples since each prescribed valuation occurs densely. Use
monotonicity of $\Lambda$ in the $a_i$ and continuity of $\LL_n$
by dominated convergence in \eqref{integral}, then expand the
differences. For $n=2$ Lemma~\ref{lem:span} expresses all such
simple-pole kernels in terms of $T_a T_b$, finishing this case.

Suppose $n\ge3$ and the proposition holds for $n-1$. For $F\in\V_{n-1}$
we have
\[
 \LL_n(T_\eps F)/\eps\longrightarrow\LL_{n-1}(F)
                       \qquad(\eps\downarrow0)
\]
since $T_\eps/\eps\to u$, the divided integrand is uniformly bounded
near zero by Taylor expansion and is $O(u^{-2})$ at infinity by
$T_\eps\le\eps u$. For $\Lambda$ we average over powers of the first
$j$ primes to retain homogeneity. Put
\[
 \mathcal F_j=\left\{\prod_{i=1}^j p_i^{-e_i}:
                      e_i\in\Z,\ j\le e_i<2j\right\},
 \qquad L_j(F)=\frac1{|\mathcal F_j|}\sum_{\eps\in\mathcal F_j}
                             \frac{\Lambda(T_\eps F)}{\eps}.
\]
By Lemma~\ref{lem:small} and countability these converge along a
single subsequence to a $\Q$-linear functional $L$ nonnegative
on both types of generators.
Replacing $F$ by $F(\delta\,\cdot)$ for fixed $\delta\in\Q_{>0}$
multiplies the average by $\delta^n$ and replaces $\mathcal F_j$ by
$\delta^{-1}\mathcal F_j$. The relative size of the symmetric
difference is at most $2\sum_p|v_p(\delta)|/j$ for large $j$,
by counting translated exponents. Since $\max\mathcal F_j\to0$,
the summands are uniformly bounded on both sets. Thus
$L(F(\delta\,\cdot))=\delta^nL(F)$, and $L=c\LL_{n-1}$ by induction.

Take $R$ as in the simple pole reduction. It satisfies
Lemma~\ref{lem:span} also for $n-2\ge1$. This leaves room for
two extra tangent factors. Write, with rational coefficients and
positive rational parameters,
\[
 R=\sum_i\alpha_i A_i T_{b_i},\qquad
 A_i=H_i\prod_{\nu=1}^{n-3} T_{a_{i,\nu}},\qquad
 H_i=1\ \text{or}\ S_{d_i},\qquad U=\sum_i\alpha_i b_i A_i .
\]
Since $A_i=O(u^{n-3})$, we have $R=uU+O(u^n)$ at zero,
hence $U=O(u^{n-1})$.
After clearing denominators by a common dilation making each $d_i$
even, $U$ is rational in $q$ with parity $(-1)^{n-1}$ and pole
multiplicities at most $n-2$, so $U\in\V_{n-1}$ by Lemma~\ref{lem:span}
and inverse dilation.

Eventually every $b_i/\eps$ is integral for all $\eps\in\mathcal F_j$.
Summing $T_{t+\eps}-T_t=T_\eps(1-T_tT_{t+\eps})$ along this grid
gives
\[
 \Lambda(R)=\frac{\Lambda(T_\eps U)}{\eps}-
 \sum_i\alpha_i\sum_{m=0}^{b_i/\eps-1}
                 \Lambda(T_\eps A_i T_{m\eps}T_{(m+1)\eps}).
\]
Grouping $U$ first is essential since $T_\eps A_i$ alone need not
belong to $\V_n$. Average along our subsequence. The first term
tends to $c\LL_{n-1}(U)$, just as for $c\LL_n$. For fixed $i$
partition $[0,b_i]$ rationally with mesh at most $\eta$. Eventually
each subinterval $[a,b]$ consists of $(b-a)/\eps$ grid cells.
By monotonicity its averaged contribution to the inner sum lies
between $(b-a)L_j(A_i T_a^2)$ and $(b-a)L_j(A_i T_b^2)$.
The corresponding bounds for $c\LL_n$ have the same limits.
Summing the limiting gaps telescopically gives
\[
 |\Lambda(R)-c\LL_n(R)|
       \le \eta c\sum_i|\alpha_i|\LL_{n-1}(A_i T_{b_i}^2).
\]
Letting $\eta\downarrow0$ proves Proposition~\ref{prop:unique}
and completes the proof of Theorem~\ref{thm:main} for $k\ge2$.

\section{The bivariate case and the realization criterion}\label{sec:two}

It remains to treat $k=1$. Put $d_f=D_{f,1}=L'(\chi,-1)$.
By taking a suitable power of a polynomial it suffices to prove
the following proposition.

\begin{proposition}\label{thm:binary}
For every negative fundamental discriminant $-f$ there is a
nonzero $P\in\Z[x,y]$ of positive degree in each variable with
$m(P)\in\Q_{>0}d_f$.
\end{proposition}

\subsection{The log-sine integral}\label{sec:logsine}
The differences of hyperbolic tangents used to control the signs
in Section~\ref{sec:kernels} disappear when $k=1$. We turn instead
to an integral on the circle in which $\chi$ gives the jumps of
a step function.

Write $e(s)=\exp(2\pi\ii s)$ and $\T=\{z\in\C:|z|=1\}$.
For a real step function $D$ of period one put
$\widehat D(j)=\int_0^1D(s)e(-js)\,\dd s$ and
$\Delta D(s)=D(s+)-D(s-)$. With
$\Cl(\theta)=\sum_{j\ge1}\sin(j\theta)/j^2$, integration by parts gives
\[
 m_\xi(D):=2\int_0^1D(s)\log|2\sin(\pi(s-\xi))|\,\dd s
 =\frac1\pi\sum_s\Delta D(s)\Cl(2\pi(s-\xi)),
\]
since $\Cl'(\theta)=-\log|2\sin(\theta/2)|$ off $2\pi\Z$.
Write $\mathcal M=m_0$. Adding a constant to $D$ leaves $m_\xi$
unchanged. We identify step functions off their breakpoints,
using right limits for point values, also after reflection.
For a distance from a marked point we take limits from larger
distances. Our functions are continuous at the marked points.

To obtain $L(\chi,2)$ we put a jump of size $\chi(a)$ at $a/f$.
We shall need the same construction for auxiliary characters of
either parity. For a nontrivial
primitive quadratic character $\delta$ of conductor $d$, put
\[
 W_\delta(s)=\sum_{1\le a\le d\{s\}}\delta(a),\qquad
 \tau(\delta)=\sum_{a=1}^d\delta(a)e(a/d).
\]
Here $\{s\}$ denotes the fractional part. The jumps at $a/d$
are $\delta(a)$, so $W_\delta(-s)=-\delta(-1)W_\delta(s)$ off
the jumps. Integration by parts and the Gauss sum give
\begin{equation}\label{eq:wcoeff}
 \widehat W_\delta(j)=\frac{\tau(\delta)\delta(-j)}{2\pi\ii j}
 \quad(j\ne0),\qquad
 \tau(\delta)=
 \begin{cases}\ii\sqrt d&\delta\ \text{odd},\\
                   \sqrt d&\delta\ \text{even}.
 \end{cases}
\end{equation}
Taking $\delta=\chi$, we have
$\widehat W_\chi(j)=-\sqrt f\,\chi(j)/(2\pi j)$ for $j\ne0$.
It follows from the $L^2$ Fourier expansion of $\log|2\sin\pi s|$
and \eqref{target} that
\begin{equation}\label{eq:bridge}
 \mathcal M(W_\chi)=-2\sum_{j\ge1}\frac{\widehat W_\chi(j)}j
        =\frac{\sqrt f}{\pi}L(\chi,2)=\frac4f\,d_f .
\end{equation}

\begin{lemma}\label{sec:small}
Proposition~\ref{thm:binary} holds if $f$ has no prime divisor greater than $3$.
\end{lemma}

\begin{proof}
The possible discriminants are $-3,-4,-8,-24$. In each case
the reduced residues $0<a<f/2$ are exactly those with $\chi(a)=1$.
Put
\[
 h_\pm(x)=\prod_{\substack{1\le a<f\\\chi(a)=\pm1}}(x-e(a/f)),
 \qquad P=(h_++yh_-)(h_-+yh_+).
\]
Then $P\in\Z[x,y]$ since its coefficients are algebraic integers
fixed by Galois. Every point of the open upper semicircle is
closer to each root of $h_+$ than to its conjugate. Thus
$|h_+|<|h_-|$. On the lower semicircle the inequality reverses.
Both factors have the same measure by Jensen's formula. Since
$m(h_+)=m(h_-)=0$, integration on the two semicircles gives
\[
 \begin{aligned}
 m(P)&=2\int_0^{1/2}\log|h_-(e(s))/h_+(e(s))|\,\dd s\\
 &=m_0(W_\chi)-m_{1/2}(W_\chi)
 =\left(2-\tfrac12\chi(2)\right)\mathcal M(W_\chi).
 \end{aligned}
\]
The second equality follows by integrating the log-sine kernel
for each conjugate pair. In the last step the Fourier series
in \eqref{eq:bridge} picks up the factor $1-(-1)^j$, leaving twice
the sum over odd $j$. The multiplier is positive, and $P$ has
bidegree $(\varphi(f),2)$.
\end{proof}

Already for $f=7$, $h_+/h_-$ has both a zero and a pole on the
upper semicircle. The preceding comparison fails.

In view of \eqref{eq:bridge}, one may ask whether a suitable linear
combination of dilates of $W_\chi$ might be nonnegative. Suppose
$D(s)=\sum_{j=1}^N v_j W_\chi(js)$, with $v_j\in\R$, has this
property and is positive on a set of positive measure. Each summand
vanishes near zero and is bounded at infinity. Partial summation,
using $W_\chi(js)=\sum_{1\le a\le fjs}\chi(a)$ for $s\ge0$, gives
\[
 0<\int_0^\infty D(s)s^{-1-\sigma}\,\dd s
 =\frac{f^\sigma}{\sigma}L(\chi,\sigma)\sum_j v_j j^\sigma
 \qquad(\sigma>0).
\]
Taking $\sigma=1/2$ we see that even the existence of such a sum
would imply $L(\chi,1/2)\ne0$.

We therefore allow changes of sign. Two points of the circle will
contribute to the measure, and a third will enter the construction
without contributing to the formula. Varying the omitted point
with the embedding is the key to the cancellation in
Section~\ref{sec:construction}. There we may assume by
Lemma~\ref{sec:small} that $f$ has a prime divisor greater than $3$.

\subsection{The measure formula}\label{sec:measure2}

We call the constant and leading coefficients in $y$ the
\emph{edges}. In Lemma~\ref{sec:small} we could treat the linear
factors separately. We now give a formula which requires no
factorization in $y$. For $0<\alpha<1$ put $p=-\cot(\pi\alpha)$,
$\rho=e(-\alpha)$ and
\[
 u=\ii\frac{1-X}{1+X},\qquad a(u)=\frac{(1+u^2)^2}{(u-p)^2},
 \qquad t=a(u)\frac{y-1}{y+1}.
\]
The poles $\infty,p$ of $a$ correspond to $X=-1,-e(\alpha)$.
We call $0,\alpha$ the \emph{active contacts}.

\begin{proposition}\label{two:formula}
Let $b\ge1$ and $M\ge 2b$ be integers. Suppose
\[
 Q(X,y)=(1+X)^{M-b}(1+\rho X)^b(1+y)^b H(u,t)
\]
is a polynomial of $y$-degree $b$ with $H\in\R[u,t]$,
$\deg_t H=b$ and $H(\ii,0)=1$. Assume both edges have logarithmic
Mahler measure zero with all roots on the unit circle and that
$H(u,-\ii v)\ne0$ for $\Im u\ge0$, $v>0$.
Write $Q_j=[y^j]Q$. Let $D$ be the periodic step function, up to a
constant, whose jumps are $\Delta D(s)=\operatorname{ord}_{X=-e(s)}(Q_0/Q_b)$.
Then
\[
 m(Q)=m_0(D)+m_\alpha(D)>0,\qquad
 m_\xi(D)=\frac1\pi\sum_s\Delta D(s)\Cl(2\pi(s-\xi)).
\]
\end{proposition}

\begin{proof}
Write $B=(1+X)^{M-b}(1+\rho X)^b$. The edges are
$Q_0=BH(u,-a)$ and $Q_b=BH(u,a)$. At $X=0,\infty$ we have
$u=\pm\ii$, $a=0$ and $H(\pm\ii,0)=1$. Thus both edges have
constant term one and leading term $\rho^bX^M$, so the jumps sum to zero.
On the torus $u=\tan(\arg X/2)$ and $t=\ii a\tan(\arg y/2)$.
The elementary factors have measure zero. Folding the $y$-circle
by reality and putting $v=|t|$ gives
\begin{equation}\label{two:double}
 m(Q)=\frac2{\pi^2}\int_0^\infty\int_\R
 \frac{a(u)\log|H(u,-\ii v)|}{(1+u^2)(a(u)^2+v^2)}\,\dd u\,\dd v .
\end{equation}
Fubini applies by integrability of the logarithms on the torus.
For $\epsilon=\pm1$ let $G_\epsilon(z)=\log H(z,\epsilon a(z))$
in the upper half-plane, normalized by $G_\epsilon(\ii)=0$.
In the disk coordinate $X=(\ii-z)/(\ii+z)$ the argument is an edge
divided by $B$, with no zeros or poles inside. The primitive
\[
 P_\epsilon(z)=\int_{\ii}^{z}G_\epsilon(w)\frac{\dd w}{1+w^2}
\]
extends continuously to the closed disk. Indeed $G_\epsilon$
is a sum of logarithms $\log(1-\omega X)$ with integer
multiplicities and $|\omega|=1$. Since
$\dd z/(1+z^2)=\dd X/(2\ii X)$, each integrated series converges
absolutely and uniformly up to the circle.

For $v>0$ the equation $a(z)=\epsilon\ii v$ has two simple upper
roots $z_{\epsilon,j}(v)$, both starting at $\ii$ and ending one
at $p$ and one at $\infty$. Indeed solve
$z+p+(1+p^2)/(z-p)=w$ for the two square roots $w$ of
$\epsilon\ii v$. The critical points are real and no root can
cross the real axis, so each quadratic has one upper root as at
$w=0$. At infinity the two solutions are $w-p+O(1/w)$ and
$p+(1+p^2)/w+O(1/w^2)$, and the two $w$'s have opposite imaginary
parts.

Choose $\log H(z,-\ii v)$ continuously on the simply connected
product of the upper half-plane and $(0,\infty)$, tending to zero
at $(\ii,0)$. Along each root it agrees with $G_{-\epsilon}$ by
continuity from $v=0$. For fixed $v>0$ the logarithm is holomorphic
in $z$ and extends locally across the real line by nonvanishing.
Close the inner contour of \eqref{two:double}
upwards with this logarithm before taking real parts. The kernel
is regular at $\ii,p$ and $O_v(|z|^{-4})$ at infinity, where the
logarithm grows at most logarithmically. At $z=z_{\epsilon,j}$
the residue is $G_{-\epsilon}(z)/(2(1+z^2)a'(z))$. Since
$a'(z)z'=\epsilon\ii$, the inner integral equals
$\pi\Re\sum_{\epsilon,j}\epsilon\,\frac{\dd}{\dd v}
P_{-\epsilon}(z_{\epsilon,j}(v))$.
Integration first over a compact subinterval and then passage
to the endpoints gives
\[
 m(Q)=\frac2\pi\Re\sum_{z=p,\infty}(P_-(z)-P_+(z))
 =\frac1\pi\Im\sum_{\xi=0,\alpha}
 \int_0^{-e(\xi)}\sum_s\Delta D(s)\log(1+Xe(-s))\,\frac{\dd X}{X}.
\]
Here $G_--G_+$ is the normalized logarithm of $Q_0/Q_b$.
The integral of each logarithm is
$-\sum_{j\ge1}e(j(\xi-s))/j^2$, with imaginary part $\Cl(2\pi(s-\xi))$.

Finally Jensen's formula for $Q$ and its reversal in $y$ gives
$2m(Q)=\int_0^1\sum_{j=1}^b|\log|\lambda_j(e(s))||\,\dd s$,
where $\lambda_j(X)$ are the roots in $y$ with multiplicity.
For real $u\ne p$ a unit root other than $\pm1$ would give a
nonzero imaginary $t$, excluded by reality and the hypothesis.
The specializations at $1,-1$ are nonzero polynomials by
$H(\ii,0)=1$ and $[t^b]H\ne0$, respectively. Hence the integrand
is positive almost everywhere.
\end{proof}

\subsection{Scalar rows and the realization criterion}\label{sec:two-active}
A factor of $H$ linear in $t$ is determined by its values at
$\pm a$. We shall make its zero a function mapping the upper
half-plane into itself. Besides $0,\alpha$ we mark an
\emph{inactive contact} $\beta\in(0,1)$ distinct from $\alpha$.
Write $r(s)=-\cot(\pi s)$, $q=r(\alpha)$ and $c=r(\beta)$.
In the coordinates of Proposition~\ref{two:formula} with $p=q$,
\begin{equation}\label{ta:notation}
 X=-e(s),\quad u=r(s),\quad
 a=\frac{(1+u^2)^2}{(u-q)^2}
   =\frac{a_0X^2}{(1+X)^2(1+e(-\alpha)X)^2},\quad a_0=\frac{16}{(\ii-q)^2},
\end{equation}
since $u-q=(\ii-q)(1+e(-\alpha)X)/(1+X)$. The three contacts
become $\infty,q,c$.

Start with two open intervals, one compactly contained in each
of $(0,\alpha)$ and $(\alpha,1)$. To the indicator of their union
add the indicators of disjoint open intervals strictly inside these
two outer intervals, and subtract the indicators of disjoint open
intervals outside them. Require finitely many distinct endpoints.
The resulting step function $D$ must vanish near $0,\alpha$ and
be constant with value $0$ or $2$ near $\beta$. Write
\[
 \mu=\int_0^1D,\qquad H_\xi=\operatorname{pv}\int_0^1
 D(s)\cot(\pi(s-\xi))\,\dd s,\qquad
 J_\xi=\int_0^1(D(s)-D(\xi))\csc^2(\pi(s-\xi))\,\dd s
\]
for $\xi=0,\alpha,\beta$. The principal value in $H_\xi$ is
symmetric. The integrand in $J_\xi$ vanishes near $\xi$.
A \emph{scalar row} is such a $D$ satisfying
\begin{equation}\label{ta:mom}
 \mu=1,\qquad \widehat D(1)=0,\qquad
 H_0=H_\alpha=H_\beta=0,\qquad J_0,J_\alpha>0.
\end{equation}
We call the six real equations the moment conditions, counting
the real and imaginary parts of $\widehat D(1)=0$ separately.
The two inequalities will determine the signs of the principal
parts at the active contacts.

Let $h_-,h_+$ be the monic polynomials with simple zeros $r(s)$
at the up and down jumps, respectively, both of degree $d$. Set
\begin{equation}\label{ta:scalar}
 Y=\frac{h_-}{h_+},\qquad M=a\frac{Y-1}{Y+1},\qquad
 G=\frac{h_-+h_+}{2a}t-\frac{h_--h_+}2,\qquad
 z_2(D)=-2\pi\ii\,\widehat D(2).
\end{equation}
The zeros of $(1+u^2)^2$ are the only possible poles in the
coefficients of $G$. To see how the moments remove them, note
that even before imposing \eqref{ta:mom} we have
\begin{equation}\label{ta:values}
 \begin{gathered}
 Y(\ii)=\exp(\pi H_0-\pi\ii\mu),\qquad
 \frac{Y'(\ii)}{Y(\ii)}=-\pi\widehat D(1),\\
 Y(r(\xi))=\exp\big(\pi(H_0-H_\xi)\big),\qquad
 \frac{Y'(r(\xi))}{Y(r(\xi))}=-\pi\sin^2(\pi\xi)J_\xi
 \quad(\xi=\alpha,\beta).
 \end{gathered}
\end{equation}
Indeed $\arg(\ii-r(s))=\pi s$ and
$\log|\ii-r(s)|=-\log\sin(\pi s)$ for $0<s<1$.
Summation by parts gives the first identity. For the second use
\[
 \frac{Y(u)}{Y(\ii)}=\prod_s(1+Xe(-s))^{\Delta D(s)},\qquad
 \sum_s\Delta D(s)e(-js)=2\pi\ii j\,\widehat D(j),
 \qquad \left.\frac{\dd X}{\dd u}\right|_{u=\ii}=\frac{\ii}2 .
\]
For $v=r(\xi)$ the sign of $Y(v)$ is $(-1)^{D(\xi)}=1$.
Summation by parts in $\log|v-r(s)|$ gives the logarithm of
$Y(v)$ since the derivative of this kernel is
$\pi(\cot(\pi(s-\xi))-\cot(\pi s))$. The two boundary terms at
a symmetric cut about $\xi$ cancel in the limit. For the logarithmic
derivative use $D-D(\xi)$ in summation by parts in $1/(v-r(s))$.
This kernel tends to zero at both ends and has derivative
$\pi\sin^2(\pi\xi)\csc^2(\pi(s-\xi))$.

\begin{lemma}\label{ta:branch}
For a scalar row, $G\in\R[u,t]$, $G(u,-a)=-h_-$, $G(u,a)=h_+$
and $G(\ii,0)=h_+(\ii)\ne0$. The function $M$ has the form
\[
 M(u)=c_\infty u+c'+\sum_v\frac{c_v}{v-u},\qquad
 c_\infty,c_v>0,\quad v\in\R,\quad c'\in\R ,
\]
where $q$ is among the distinct poles $v$. It maps the upper
half-plane into itself and has a simple zero at $c$. In particular
$J_\beta<0$. Also $z_2(D)\ne0$ and $M(\ii)=2a_0/z_2(D)$.
\end{lemma}

\begin{proof}
By \eqref{ta:values} and the product expansion,
$Y(\ii)=-1$ and $Y(u)/Y(\ii)=1+z_2(D)X^2+O(X^3)$.
Thus $(1+u^2)^2$ divides $h_-+h_+$ and the assertions about $G$
follow by substitution.

Let $k,l$ count the inner positive intervals and the negative
intervals, so $d=2+k+l$. If $m$ of the outer intervals contain
inner intervals, there are $k-m$ gaps between consecutive inner
intervals in the same outer interval. In each such gap, and in
each negative interval, $Y$ is negative with endpoint limits
$-\infty$ and $0$ in increasing order of $u$. Thus $h_-+h_+$ has
at least $k-m+l$ real roots in addition to the four roots already
counted with multiplicity at $\pm\ii$. Consequently
\[
             2+k+l=\deg(h_-+h_+)\ge4+k-m+l.
\]
Since $m\le2$, equality must hold. Thus each outer interval contains
an inner interval, the multiplicities at $\pm\ii$ are exactly two,
and in each of the indicated gaps and negative intervals $Y$
crosses $-1$ just once, with positive derivative.
At each crossing $v$ the residue of $M$ is $-2a(v)/Y'(v)<0$.
The multiplicity at $\ii$ gives $z_2(D)\ne0$, and the expansions
of $Y$ and $a$ there give $M(\ii)=2a_0/z_2(D)$.

By \eqref{ta:values}, $Y(q)=1$ and $Y'(q)<0$. Thus $q$ is a
simple pole of $M$ with residue $(1+q^2)^2Y'(q)/2<0$.
At infinity $\sum_s r(s)\Delta D(s)=-\pi J_0$ gives
$Y=1+\pi J_0/u+O(u^{-2})$ and $c_\infty=\pi J_0/2>0$.
This proves the partial fraction expansion. Since $Y(c)=1$,
we have $M(c)=0$, and the expansion gives
$0<M'(c)=a(c)Y'(c)/2$. Now \eqref{ta:values} gives $J_\beta<0$.
\end{proof}

Call rows \emph{separated} if for each real $u\ne q,c$ at most
one $Y_i$ takes a value in $\{1,-1\}$. Equivalently, zeros and
poles of distinct $M_i$ do not meet away from the contacts.
We ensure this by \hyperref[par:seven]{interpolation} in
Subsection~\ref{sec:tracker}.

Rotation and reflection preserve $|z_2|$. Reflecting the rows and
contacts together replaces $Y,M$ by $1/Y(-u),-M(-u)$, since
$r(-s)=-r(s)$ and up and down jumps are interchanged.
In particular separation is preserved.

In a product of linear factors only the uncancelled jumps need
satisfy an arithmetic condition. This allows us to move opposite
jumps together, even to irrational positions.
Let $E$ be a CM field, with ring of integers $\mathcal O_E$, and
let $\Sigma$ contain one embedding from each conjugate pair.
Choose three distinct roots of unity in $E$. At each $\sigma\in\Sigma$
order their images as $e(-t_1),e(-t_2),e(-t_3)$, with the order
allowed to depend on $\sigma$. Thus the contacts in the $x$-plane
are $-e(t_j)$. The first two are active. Take $b$ scalar rows
$R_{\sigma,i}$ in the coordinate $s=t-t_1$ with
$\alpha=\{t_2-t_1\}$ and $\beta=\{t_3-t_1\}$. Write
\[
 D_\sigma(t)=\frac1b\sum_{i=1}^b R_{\sigma,i}(t-t_1),\qquad
 N_\sigma=\sum_{i=1}^b d_{\sigma,i},
\]
where $d_{\sigma,i}$ counts the up jumps. At positions where an
up jump and a down jump coincide, cancel them. The remaining jumps
give two polynomials with constant term one,
\begin{equation}\label{eq:unmatched}
 A_{0,\sigma}=\prod_t(1+xe(-t))^{(b\Delta D_\sigma(t))_+},
 \qquad A_{b,\sigma}=\prod_t(1+xe(-t))^{(-b\Delta D_\sigma(t))_+}.
\end{equation}
Only these two polynomials need to satisfy an arithmetic condition.

\begin{theorem}[Simultaneous realization of rows]\label{thm:rows}
Suppose $b\ge3$, the rows at each embedding are separated,
$N_\sigma\ge4b+10$, and
\begin{equation}\label{eq:gain}
             \sum_{\sigma\in\Sigma}\sum_{i=1}^b
                       \log|z_2(R_{\sigma,i})|>0 .
\end{equation}
Suppose the pairs in \eqref{eq:unmatched} are the images of
$A_0,A_b\in\mathcal O_E[x]$ with the same leading coefficient,
a root of unity. Then there exists $Q\in\mathcal O_E[x,y]$ of
bidegree $(M,n)$ with $M\ge 2n$, $n/b\in\Z_{>0}$ and edge quotient
$(A_0/A_b)^{n/b}$. For each $\sigma\in\Sigma$ the polynomial
$\sigma Q$ in the coordinate $X=e(-t_1)x$ satisfies
Proposition~\ref{two:formula} with $n$ in place of $b$. In particular
\begin{equation}\label{eq:rowmeasure}
        m(\sigma Q)=n\big(m_{t_1}(D_\sigma)+m_{t_2}(D_\sigma)\big)>0 .
\end{equation}
\end{theorem}

Indeed, the orders of the edge quotient in the original coordinate
are $(n/b)b\Delta D_\sigma=n\Delta D_\sigma$. Rotation takes
the two active positions to $0,\alpha$, so Proposition~\ref{two:formula}
gives \eqref{eq:rowmeasure}. The substitution
$(x,y)\mapsto(\bar x,\bar y)$ on the torus shows that the two
members of a conjugate pair have equal measure. By additivity,
\begin{equation}\label{eq:normformula}
 m\big(N_{E/\Q}Q\big)=2n\sum_{\sigma\in\Sigma}
        \big(m_{t_1}(D_\sigma)+m_{t_2}(D_\sigma)\big).
\end{equation}
Here the norm is taken with $x,y$ fixed. For fixed $b$, the
averages $D_\sigma$ determine both \eqref{eq:unmatched} and
\eqref{eq:rowmeasure} after division by $n$. By contrast,
\eqref{eq:gain} depends on the decomposition of each average.
We exploit this freedom in Section~\ref{sec:construction}.
The coefficient $z_2$ enters the proof of the theorem in
Section~\ref{sec:realization} through \eqref{ta:gain}.

\section{Construction of scalar rows}\label{sec:construction}

The jumps of the averages determine the algebraic data in
\eqref{eq:unmatched}. We first approximate the averages subject
to Galois symmetry and cancellation of the unwanted $L$-values.
We then arrange their local behaviour at the contacts so that
they split into scalar rows.

\subsection{Auxiliary characters and approximation on the circle}
\label{sec:inactive-isolation}
Assume $f$ has a prime divisor greater than $3$ and put
$K=\Q(\sqrt{-f})$. A root of unity $-e(s)$ of either edge must
occur with the same multiplicity as its conjugates over $E$.
Thus we want jumps which transform predictably under $s\mapsto hs$.
The functions $W_\delta$ are particularly suited to this purpose.

The choice of $E$ is dictated by the characters arising when we
vary the active contacts in Subsection~\ref{sec:orders}. For
positive fundamental discriminants $\Delta_1,\ldots,\Delta_4$
to be chosen below, write $\xi_i=\chi_{\Delta_i}$. Put
\[
 q=\operatorname{lcm}(12,\Delta_1,\ldots,\Delta_4),\qquad
 \psi=\chi_{12},\qquad \xi_I=\prod_{i\in I}\xi_i,\qquad
 E=K(\zeta_{12},\sqrt{\Delta_1},\ldots,\sqrt{\Delta_4}).
\]
Consider the map from $(\Z/q\Z)^\times$ to
\[
 G=(\mathbb Z/12\mathbb Z)^\times\times\{\pm1\}^4,\qquad
 g\longmapsto (g\bmod12,\xi_1(g),\ldots,\xi_4(g))
\]
which we shall make surjective. For a character $\eta$ of $G$, let
$\theta_\eta$ be the primitive character inducing $\chi\eta$ and
$d_\eta$ its conductor. All characters of $G$ are real. We form
products on the units of a common modulus. We also write $g$ for
its image in $G$, and expressions such as $5g/12\bmod1$ refer to
its first coordinate. In particular, we shall use the set of $23$
nontrivial even characters given by
\begin{equation}\label{iso:modes}
 \mathcal S=
 \{\xi_I:\varnothing\ne I\subseteq\{1,2,3,4\}\}
 \ \cup\ \{\psi\xi_I:1\in I\subseteq\{1,2,3,4\}\}.
\end{equation}

\begin{lemma}\label{iso:twists}
The discriminants can be chosen so that the map to $G$ is
surjective, $f\nmid q$, and $G=\operatorname{Gal}(E/K)$.
For each $\eta\in\mathcal S$ one has
$L(\theta_\eta,\sigma)>0$ for all real $\sigma>0$.
If $1\in I$, both $d_{\xi_I}$ and $d_{\psi\xi_I}$ have $2$-part $8$.
If $\eta\in\mathcal S$ and $d_\eta$ is odd, then
$\theta_\eta(3)\ne1$.
\end{lemma}

\begin{proof}
The only possible real zero in the open critical strip is at
$1/2$ \cite{Alp,LeanGRH,Suth}. Since $L(\theta_\eta,\sigma)>0$ for
$\sigma\ge1$, we need only exclude this zero.

Choose $\Delta_i$ in the order $2,4,3,1$. At each stage take a new
odd squarefree $h\in(Y,2Y]$ prime to $6f$ and the preceding
discriminants. Write $D(m)$ for the positive fundamental discriminant
of $\Q(\sqrt m)$. For the first three choices put $\Delta_i=D(ch)$,
where $c=1$ except that $c=3$ for $i=3$ if $f$ is odd and $3\nmid f$.
In that case require $\xi_4(3)=-\chi(3)$ at the preceding stage.
If $8\nmid f$, prescribe $ch\equiv1\bmod4$ except for $i=2$ with
$f$ odd, when we prescribe $ch\equiv3\bmod4$. If $8\mid f$ leave
both classes free. Finally take
$\Delta_1=D(2^{1-\epsilon}h)$, $\epsilon=\mathbf1_{8\mid f}$,
with no residue condition.

At each stage impose nonvanishing for all new products in
\eqref{iso:modes}, that is, $1,2,4,16$ conditions in turn. To see
why they hold simultaneously, fix one product. Its discriminant
is $-Ch$ for a fixed $C>0$. Indeed, in the first three stages
all new square classes are odd. For $8\nmid f$ the class modulo
four fixes the $2$-part $1$ or $4$, whereas for $8\mid f$ the
$2$-part is always $8$. At the last stage the signed squarefree
part of $-f\,3^e\prod_{i\in J}\Delta_i$, $J\subseteq\{2,3,4\}$,
$e=0,1$, is $-2^\epsilon C'$ with $C'$ fixed and odd. Thus
$C=8C'$ in both classes of $h$.

Consequently $h\mapsto-Ch$ parametrizes the \emph{whole} negative
family of this $2$-adic type in $(CY,2CY]$ in absolute value,
subject to fixed odd local conditions. For types $1,4$ the chosen
class of $h\bmod4$ follows from fundamentality, and for type $8$
we never restrict it. The odd primes of $C$ must ramify and the
other primes excluded from $h$ must be unramified. The one symbol
condition at $3$ changes by a fixed sign since $3\nmid C$ at that
stage when it is imposed. Apply \cite[Theorem~2]{OKAF} with a
fixed cutoff containing these primes, summing over unspecified
symbols. The cutoff is $o(\log Y)$ with earlier choices fixed.
Pulled back to the common set of $h$, the exceptional proportion
is at most $1-p_*+o(1)$ for each product, where
$p_*=0.9453419890$. Since $16(1-p_*)<1$, the union cannot exhaust
the set.

Among the twists in $\mathcal S$, odd conductors occur only for odd $f$ and nonempty subsets of
$\{3,4\}$. If $3\mid f$ or the subset contains $3$, the character
is ramified at $3$. Otherwise $(\chi\xi_4)(3)=-1$. Finally each
$\Delta_i$ has a separate prime divisor outside $6f$, giving
surjectivity by the Chinese remainder theorem. A prime of $f$
outside $6$ does not divide $q$, so $f\nmid q$ and
$K\cap\Q(\zeta_q)=\Q$ by the conductor criterion. Restriction
to the quadratic fields and to $\Q(\zeta_{12})$ gives the asserted
Galois group.
\end{proof}

Since $E=\Q(\sqrt f,\sqrt3,\sqrt{\Delta_1},\ldots,\sqrt{\Delta_4})(\ii)$,
it is a CM field. The $64$ embeddings extending the embedding of
$K$ with $\Im\sqrt{-f}>0$ give one representative of each conjugate
pair. We index them by $G$.

To approximate functions on the circle we first recover the first
harmonic of $W_\delta$. We need uniformity even at the jumps.

\begin{lemma}[Uniform M\"obius inversion]\label{lem:power-mobius}
Let $\delta$ be as in \eqref{eq:wcoeff}. Uniformly for $s\in\R$,
$X\ge2$ and any fixed $B>0$,
\[
 \sum_{n\le X}\frac{\mu(n)\delta(n)}n W_\delta(ns)=
 \frac{\sqrt d}{\pi}
 \begin{cases}
  1-\cos(2\pi s)&\delta\ \text{odd},\\
  \sin(2\pi s)&\delta\ \text{even}
 \end{cases}
 +O_{B,d}((\log X)^{-B}).
\]
\end{lemma}
\begin{proof}
Partition $[0,1)$ into half-open intervals using $0$ and all jumps
of $W_\delta(ns)$, $n\le X$. By right continuity we may replace
$\{s\}$ by the left endpoint $a/b$ of its interval, with $b\le dX$.
The discrete Fourier coefficients $c_k$ of $W_\delta(j/b)$ on
$\Z/b\Z$ satisfy $|c_0|\le d$ and
$|1-e(-k/b)|\,|c_k|\le d/b$ for $0<k<b$, by the bound $d$ on
the cyclic variation. Thus $\sum_k|c_k|\ll d\log(2b)$.
Expand both $W_\delta(na/b)$ and $\delta(n)$ in finite Fourier
series. Davenport's uniform bound for $\sum_{n\le X}\mu(n)e(n\theta)$
\cite{Dav,GreenTao} now gives
\[
 \sup_s\left|\sum_{n\le X}\mu(n)\delta(n)W_\delta(ns)\right|
        \ll_{B,d} X(\log X)^{-B-2}.
\]
Partial summation gives uniform convergence with the required
tail. By \eqref{eq:wcoeff} the limit has $j$th Fourier coefficient
$\widehat W_\delta(j)\sum_{n\mid |j|}\mu(n)$ for $j\ne0$.
Only the frequencies $\pm1$ and a constant remain. Right continuity
makes the Fourier identity pointwise, and the value at $0$ fixes
the constant.
\end{proof}

Use the three labels $c=0,6,5$ for the contacts
$t_{c,g}=cg/12\bmod1$. Translation must precede projection on
characters since it depends on the embedding. We write
\[
 V_g^{(c)}(s)=V_g(s+t_{c,g}),\qquad
 V_\eta(s)=|G|^{-1}\sum_{g\in G}\eta(g)V_g(s).
\]
Using the Fourier and log-sine conventions of Section~\ref{sec:two},
extended to continuous functions, write
\[
 \mathcal H(V)=\operatorname{pv}\int_0^1 V(s)\cot(\pi s)\,\dd s,
 \qquad M_{c,g}(V)=\mathcal M(V_g^{(c)}).
\]
Principal values are taken symmetrically on the circle whenever
they exist. We use them only for functions constant near the
singularity or with modulus of continuity $O(t\log(2/t))$.
Let $D$ be a vector of step functions with rational values and
rational breakpoints. Let $L_c$ be a common multiple of $q,f$ and all
breakpoint denominators and put $T_{L_c}=L_c^{-1}\Z/\Z$. Set
the jumps to zero at the other points of this grid. We call $D$
equivariant if
\begin{equation}\label{iso:equiv}
 \Delta D_{hg}(hs)=\Delta D_g(s)
 \qquad(s\in T_{L_c},\ h\in(\Z/L_c\Z)^\times,\ \chi(h)=1).
\end{equation}
This persists on passing to a multiple of $L_c$ since
multiplication by a unit preserves denominators. Write $-g$ for
the product with $(-1\bmod12,1,1,1,1)$ in $G$. This operation
fixes $K$ and differs from complex conjugation. We also impose
reflection symmetry $D_{-g}(-s)=D_g(s)$ off jumps.

\begin{lemma}\label{iso:approx}
Let $V_g$ be real continuous periodic functions with
$V_{-g}(-s)=V_g(s)$ and $\widehat V_g(j)=O(|j|^{-2})$ for $j\ne0$.
Suppose their means and contact values are rational,
$\widehat V_g(1)=0$, and $\mathcal H(V_g^{(c)})=0$ for all $c,g$.
For every sufficiently large integer $X$ there is
an equivariant step vector $D^0$ with rational values, rational
breakpoints and simultaneous reflection symmetry satisfying
these equations with the same means and contact values, with
\[
 \|D_g^0-V_g\|_\infty=O((\log X)^{-20}).
\]
All breakpoint denominators are $O(X)$, and $D_g^0$ is constant
in a neighborhood of each contact of radius $c_0/X$ with $c_0>0$
fixed. For a fixed rational array $a_{g,c}$ suppose further that
\begin{equation}\label{iso:weighted}
 S_h(V):=\sum_{g,c}a_{g,c}M_{c,hg}(V)
                 \quad\text{is independent of }h\in G .
\end{equation}
We may preserve this condition, in which case
$S_1(D^0)\in(4d_f/f)\Q$.
\end{lemma}

\begin{proof}
Let $\eta$ be a character of $G$, and abbreviate
$\theta=\theta_\eta$ and $d=d_\eta$. If $d\mid q$, then $\chi$
would be induced modulo $q$, contrary to $f\nmid q$. In particular
$\theta$ is nontrivial.

We work in the real span of
\begin{equation}\label{iso:gen}
             \eta(g) W_\theta(ns),\qquad n\ge1,
\end{equation}
as $\eta$ runs through the characters of $G$, adding the fixed
vector of constants $(V_g(0))_g$. Take the grid modulus divisible
by $nd$ for a generator of frequency $n$. Its jump at
$\ell/(nd)$ is $\eta(g)\theta(\ell)$, so equivariance follows from
$\theta(h)=\eta(h)$ when $\chi(h)=1$. Reflection symmetry follows from
$\theta(-1)=-\eta(-1)$. No generator has a jump at a contact, since
the reduced denominator of a jump of $W_\theta(ns)$ is a
multiple of $d$, and $d\nmid12$.

The point of these generators is that the constraints become
rational after projection. Translation by $t_{c,g}$ preserves
both symmetries since $t_{c,hg}=ht_{c,g}$. For a rational
equivariant $D$ with reflection symmetry, the jump of
$(D^{(c)})_\eta$ at $hs$ is $\theta(h)$ times its jump at $s$.
For $\chi(h)=1$ this is equivariance, and for $\chi(h)=-1$ apply
it to $-h$ and reverse the jump by reflection. Thus a nonzero
jump at reduced denominator $b$ forces $d\mid b$ by primitivity,
since the kernel of reduction to units modulo $b$ fixes the jump.
For $b=dm$ the jumps of exact denominator $b$ are a rational
multiple of those of
$\sum_{r\mid m}\mu(r)\theta(r)W_\theta(ms/r)$.
Indeed the jump of this sum at $\ell/b$ is
$\theta(\ell)\sum_{r\mid(\ell,m)}\mu(r)$. This expresses the
projection, up to a constant, in the rational span of the dilates.

On the generators the means, contact values and
$2\pi\ii\widehat D_\eta(1)/\tau(\theta)$ are rational.
The two functionals on the projected dilates are given by
\[
\begin{array}{c|cc}
 &\mathcal M(W_\theta(n\,\cdot))&\mathcal H(W_\theta(n\,\cdot))\\ \hline
 \theta\ \text{odd}&\sqrt d\,L(\theta,2)/(\pi n)&0\\
 \theta\ \text{even}&0&\sqrt d\,L(\theta,1)/\pi .
\end{array}
\]
Here constants contribute zero, and the first column follows
from \eqref{eq:wcoeff}. For the second
use parity and the cotangent multiplication formula to reduce to
$\theta$ even, $n=1$. Integration by parts gives
$-\pi^{-1}\sum_{a=1}^{d-1}\theta(a)\log|1-e(a/d)|$, evaluated
by the Fourier series of the logarithm and the Gauss sum.
Thus each projected Hilbert
equation is rational after division by its nonzero factor, or
automatic. The same holds for \eqref{iso:weighted}, whose
nonconstant Fourier coefficients must vanish, namely
\[
 \sum_c\Big(\sum_g a_{g,c}\eta(g)\Big)
      \mathcal M((V^{(c)})_\eta)=0\qquad(\eta\ne1).
\]
The constant coefficient uses only $\theta=\chi$, so for a rational
combination satisfying these equations the common value belongs to
$(4d_f/f)\Q$ by \eqref{eq:bridge}.

Expand the projections of $V_g(s)-V_g(0)$ in $1-\cos(2\pi js)$
or $\sin(2\pi js)$ according to parity. Truncate at $\sqrt X$ and
apply Lemma~\ref{lem:power-mobius} at $js$ with cutoff $X/j$
and $B=22$. Since the coefficients are $O(j^{-2})$, this gives
a real combination with $n\le X$ and uniform error
$O((\log X)^{-22}+X^{-1/2})$. Every jump is at distance at least
$1/(12X\max_\eta d_\eta)$ from the contacts. Outside these
neighborhoods the Hilbert errors lose at most a factor $\log X$.
Inside, use constancy of the approximant and the modulus
$O(t\log(2/t))$ of $V$, obtained by splitting its Fourier series
at $1/t$. All normalized equations therefore have error
$O((\log X)^{-21})$.

After subtracting the fixed constants, the desired right side
lies in the image of the real span of \eqref{iso:gen} under the
constraint map, since that image is finite dimensional and closed.
Correct the errors on fixed generators mapping to a basis.
Their coefficients change by $O((\log X)^{-21})$, and their
frequencies are $\le X$ for large $X$. By row reduction rational
solutions are dense in the resulting finite rational system.
An approximation within $(\log X)^{-22}$ in coefficient $\ell^1$
suffices since all generators are uniformly bounded.
\end{proof}

\subsection{Cancellation and local modifications}\label{sec:orders}
The $64$ sums in \eqref{iso:weighted} will agree by just two
linear identities. The point is to use the opposite pair of
contacts at fourteen of the sixteen sign vectors and the two
other pairs once each.

\smallskip\noindent\phantomsection\label{par:configurations}\emph{The three configurations.}
Take $1,-1,e(-5/12)\in E$, with labels $0,6,5$ as above. Write
$x=(\xi_1(g),\ldots,\xi_4(g))$, $x_+=(1,1,1,1)$ and $x_-=(-1,1,1,1)$.
The active labels are $\{0,5\}$ at $x_+$, $\{6,5\}$ at $x_-$ and
$\{0,6\}$ elsewhere. Put $(U,V)=(0,6)$ if $\psi(g)=1$ and $(6,0)$
otherwise. For fixed $g\bmod12$ order the contacts as follows,
with the inactive one last.
\[
 \begin{array}{c|c|c|c}
 \text{type}&\text{condition}&\text{order}&(0,\alpha,\beta)\\ \hline
 X&x=x_\pm,\ \xi_1(g)\psi(g)=-1&(V,5,U)&(0,1/12,1/2)\\
 Y&x=x_\pm,\ \xi_1(g)\psi(g)=1 &(U,5,V)&(0,5/12,1/2)\\
 Z&x\ne x_+,x_- &(U,V,5)&(0,1/2,5/12)
 \end{array}
\]
If $t_1,t_2,t_3$ are the ordered positions $t_{c,g}$, the last
column gives their coordinates in $s=\varepsilon_g(t-t_1)$.
Indeed $5g/12-t_{U,g}\equiv\chi_{-3}(g)\,5/12\bmod1$, so take
$\varepsilon_g=\chi_{-3}(g)$ in types $Y,Z$ and its negative in
type $X$. Replacing $g$ by $-g$ reflects the circle and preserves
the type.

Transport one function of $s$ for each type to all corresponding
embeddings and take $a_{g,c}$ to be the indicator of activity in
\eqref{iso:weighted}. Locally write $a=\alpha,b=\beta$ and
\[
 u(D)=m_0(D)-m_b(D),\qquad v(D)=m_a(D)-m_b(D),\qquad
 g(D)=|z_2(D)|.
\]
By evenness of the logarithmic kernel these differences are
unchanged by reflection. If $h$ has sign vector $d$, then
\[
 \frac{S_1-S_h}{4}=
 \begin{cases}
 0&d=x_+,\\
 u(X)+u(Y)&d=x_-,\\
 v(X)+v(Y)+u(Z)+v(Z)&\text{otherwise}.
 \end{cases}
\]
Indeed the coefficient at $(g,c)$ in the difference is
$a_{g,c}-a_{h^{-1}g,c}$. For each residue modulo $12$, flipping
only the first sign exchanges the exceptional pairs, retaining
label $5$ and losing the first active label at each. Any other
nonidentity change exchanges the two exceptional pairs with two
ordinary ones. At $X,Y$ we lose the second label, and at the
two affected $Z$'s we lose each active label once.

A \emph{fractional row} has the two outer intervals, six moments,
contact conditions and positive active slopes of a scalar row,
but allows any levels in $[1,2]$ inside the intervals and in
$[-1,0]$ outside. In particular it is constant near the contacts
with values $0,0,0$ or $0,0,2$ in the stated order. It has
\emph{strict slack} on an interval if the levels stay a positive
distance from the endpoints of their allowed ranges. For a mixture
$\sum_j p_jD_j$ its \emph{gain} is $\sum_jp_j\log g(D_j)$.
While $u,v$ are linear in the average, the gain depends on its
decomposition. Here $Z$ counts fourteen times in the gain but
only once in the cancellation equations.

\begin{lemma}\label{fr:rows}
There exist four fractional step rows, each with strict slack on
a nonempty open interval, with the following contact positions,
inactive values and strict lower bounds for $g$.
\[
\begin{array}{c|ccc|c}
  D&a&b&D(b)&\text{lower bound for }g(D)\\ \hline
  X&1/12&1/2&2&.00008\\
  Y_0&5/12&1/2&2&.0013\\
  Y_1&5/12&1/2&0&2\\
  Z&1/2&5/12&0&3.3
\end{array}
\]
For some $0<\lambda_Y<1$, the mixture $Y=(1-\lambda_Y)Y_0+\lambda_Y Y_1$
satisfies
\begin{equation}\label{fr:cost}
 u(X)+u(Y)=0,\qquad v(X)+v(Y)+u(Z)+v(Z)=0 .
\end{equation}
Moreover
\[
 \mathcal G:=g(X)g(Y_0)^{1-\lambda_Y}g(Y_1)^{\lambda_Y}g(Z)^{14}>1.
\]
\end{lemma}

See Appendix~\ref{sec:four-rows} for the proof. The weight
$\lambda_Y$ need not be rational. We shall make the weights
rational before prescribing the jumps.

\smallskip\noindent\emph{Rows with short gaps.}
To accommodate the arithmetic approximation we shall also use
rows which rise to one very near each active contact and fall
from two to one even nearer to the inactive one. Put
\[
 r(\alpha,\beta)=\frac{\sin^2(\pi\alpha)}
 {1-\cos(\pi\alpha)\cos(\pi(2\beta-\alpha))}.
\]

\begin{lemma}\label{lem:gaps}
For $0<\eta<r(\alpha,\beta)$ and all small $h>0$ there is a
fractional step row $P_h$ given by
\[
 P_h=1-\mathbf1_{|s|<h}-\mathbf1_{|s-\alpha|<h}
       +\mathbf1_{|s-\beta|<\eta h}+h\sum_j p_j(h)\mathbf1_{I_j},
\]
where distances are measured on the circle, the fixed intervals $I_j$ have
closures away from all contacts, and their six moment columns
have rank six. The coefficients are smooth and strictly positive
up to $h=0$, and
\begin{equation}\label{track:smallgain}
 J_0(P_h),J_\alpha(P_h)\gg h^{-1},\qquad |z_2(P_h)|\asymp h.
\end{equation}
\end{lemma}
\begin{proof}
Before the last sum, the deficit in the six moments divided by
$h$ extends smoothly to zero, as each cotangent integrates to
zero on its own symmetric interval. For
$F(s)=(1,\cos(2\pi s),\sin(2\pi s))$ its first three entries
in the limit are $B=2(F(0)+F(\alpha)-\eta F(\beta))$. We have
$B_0>0$ since $r\le1+|\cos(\pi\alpha)|<2$, and
\[
 B_0^2-B_1^2-B_2^2=16\sin^2(\pi\alpha)(1-\eta/r)>0 .
\]
Consider the cone generated by moment columns of interval indicators
away from the contacts. Its dual consists of linear combinations
of the densities nonnegative there, by testing short intervals.
All cotangent coefficients vanish since each pole changes sign.
The remaining functions are $v\cdot F$ with
$v_0\ge(v_1^2+v_2^2)^{1/2}$. Thus every nonzero dual vector pairs
strictly positively with the limiting deficit, which is therefore
interior to the closed cone. Enclose it in a small simplex there
and approximate the vertices by points in the cone. The resulting
strict interior representation gives positive coefficients and
rank six. Varying a fixed invertible minor gives smooth positive
coefficients for small $h$ and also absorbs any further moment
error $o(h)$ by changes $o(1)$ in the $p_j$.

The $I_j$ lie inside the two outer intervals
$(h,\alpha-h),(\alpha+h,1-h)$ for small $h$. The row is nonnegative,
and distances between $h$ and $2h$ give the slope bounds.
Integrate $P_h-1$ against $\sin^2(\pi s)\sin^2(\pi(s-\alpha))$.
The gaps cost $O(h^3)$, the plateau gives $\gg h$ and all remaining
terms are nonnegative. Only the second harmonics survive, proving
the lower bound for $|z_2|$. The upper bound follows in $L^1$.
\end{proof}

\smallskip\noindent\phantomsection\label{sec:pulse}\emph{Local variations.}
For type $j$ we shall prescribe an increase $A_j p$ at both
active contacts and a decrease $B_jp+C_j r'$ at the inactive
one. The choice is constrained both by the geometry of the gaps
and by cancellation over the embeddings. Take
\[
 \begin{array}{c|cccc|c}
 j&A_j&B_j&C_j&\eta_j&r_j=r(\alpha,\beta)\\ \hline
 X&1&6&1&1/32&(2-\sqrt3)/(6+\sqrt3)\\
 Y&3&4&1&3/4 &(2+\sqrt3)/(6-\sqrt3)\\
 Z&3/14&4/14&1/14&3/4&1
 \end{array}
\]
First, the gaps are admissible and the decrease outweighs
the rescaled increase at the central point,
\begin{equation}\label{eq:budget}
  1/40<\eta_j<r_j,\qquad B_j>A_j/\sqrt{\eta_j}.
\end{equation}
Second, write $J_g(p,r')$ for the signed changes in label order
$0,6,5$. Then for fixed rational vectors $v_\lambda,w_\lambda$,
\begin{equation}\label{iso:mask}
 J_g(p,r')=-\frac{r'}{16}(1,1,1)
       +\sum_{\lambda\in\mathcal S}\lambda(g)
                   (p\,v_\lambda+r'w_\lambda).
\end{equation}
Indeed $B_X=14A_Z+A_Y$, $B_Y=14A_Z+A_X$ and $14B_Z=A_X+A_Y$,
giving the indicated mean over the signs for each residue.
Put $R=\frac18\prod_{j=2}^4(1+\xi_j)$, the indicator of the
two exceptional vectors. The half difference of the first two
entries is $R\xi_1(7p+r')/2$, while their sum and the last
entry lie in the span of $1,R,R\xi_1\psi$. This proves the
expansion and shows that the first two coordinates of each vector
coincide whenever $d_\lambda$ is odd, by Lemma~\ref{iso:twists}.

To express these displacements in terms of \eqref{iso:gen}, it is
convenient to use a logarithmic variable. For $\eta\in\mathcal S\cup\{1\}$ write
$\delta=\theta_\eta$, $d=d_\eta$ and put
\[
 F_\eta^0(y)=W_\delta(e^y/d),\qquad
 F_\eta(y)=
 \begin{cases}
 \big(F_\eta^0(y)+3F_\eta^0(y-\log3)\big)/4,
      &\eta\ne1,\ d\ \text{odd},\ \delta(3)=-1,\\
 F_\eta^0(y),&\text{otherwise}.
 \end{cases}
\]
In particular $F_1(y)=W_\chi(e^y/f)$.
Each $F_\eta$ vanishes for $y<0$, is positive on $(0,\log2)$,
and for $\sigma>0$ has Laplace transform
\begin{equation}\label{iso:laplace}
 \int_{\mathbb R}F_\eta(y)e^{-\sigma y}\,dy
 =\frac{L(\delta,\sigma)}{\sigma}
 \begin{cases}
 (1+3^{1-\sigma})/4,&\text{in the first case above},\\
 1,&\text{otherwise}.
 \end{cases}
\end{equation}
This follows from $W_\delta(t/d)=\sum_{j\le t}\delta(j)$ by partial
summation. Lemma~\ref{iso:twists} gives strict positivity of all
these transforms except possibly that of $F_1$. The extra term
in the definition of $F_\eta$ for odd $d$ and $\delta(3)=-1$
will arise from the two shifts by thirds in the next proof.

The nominal frequency $n>0$ determines the scale while its residue
$a\bmod12$ determines the shifts. For now let these be independent.
The changes of the generator at distance $s>0$ on either side are
\begin{equation}\label{iso:rule}
 \eta(g)\big(W_\delta(a t_{c,g}\pm ns)-W_\delta(a t_{c,g})\big)_{c=0,6,5}.
\end{equation}
For an integer $n\equiv a\bmod12$ this is just the change in
\eqref{iso:gen} from the contact to a point on either side of it.
We take outward limits at jumps. Lemma~\ref{iso:round} below
will allow us to return to integer frequencies.

\begin{lemma}\label{iso:rules}
For any scale $u>0$, the rules \eqref{iso:rule} realize
$\eta(g)F_\eta(\log(us))v$. The allowed vectors $v$ are as follows.
\begin{itemize}
 \item $v$ proportional to $(1,1,1)$ when $\eta=1$,
 \item any $v$ with equal first two coordinates when
       $\eta\in\mathcal S$ and $d$ is odd,
 \item arbitrary $v$ when $\eta\in\mathcal S$ and $d$ is even.
\end{itemize}
The frequencies are fixed positive multiples of $u$ and the
weights are independent of $u,s,g$. For rational $v$ the weights
are rational.
\end{lemma}

\begin{proof}
Suppress the factor $\eta(g)$ and write $W=W_\delta$,
$F=F_\eta^0(\log(us))$. With $n=u/d$ the class $0$ gives
$F(1,1,1)$. This suffices for the trivial character.
When $d$ is even, the variation at a half-period shift equals
the negative of the original variation. Indeed
$\delta(j+d/2)=-\delta(j)$ by primitivity, since $4\mid d$.
The class $6$ therefore gives $F(1,1,-1)$. Averaging the classes
$3,9$ gives $F(1,-1,0)$, since the shifts $1/4,3/4$ at label $5$
cancel. The three vectors span the full space.

For odd $d$ and $\eta\ne1$, subtract the average of classes
$4,8$ from class zero. The first two entries vanish and the last
is $(3W(ns)-\delta(3)W(3ns))/2$. Indeed summing over the three
shifts by thirds gives $\delta(3)W(3ns)$ for the variation,
by \eqref{eq:wcoeff} and subtraction at zero. By Lemma~\ref{iso:twists}
take $n=u/d$ for $\delta(3)=0$ and $n=u/(3d)$ for $\delta(3)=-1$.
The last entry is then a nonzero multiple of $F_\eta(\log(us))$.
Class zero supplies this function in all coordinates, using
frequencies $n,3n$ in the latter case.
\end{proof}

An individual jump is sensitive to rounding its frequency.
Averaging the scale first removes this difficulty. In logarithmic
coordinates a uniform average on $[0,1]$ is convolution with
$k(y)=e^{-y}\mathbf1_{y\ge0}$.

\begin{lemma}\label{iso:round}
In the local rules of Lemma~\ref{iso:rules} one may replace
$F_\eta$ by $F_\eta*k*\nu$, where $\nu$ is any fixed finite
signed measure supported on $[0,\infty)$. Take a fixed finite
sum of these rules and integrate with any signed measure of
total variation $O(\gamma)$ on scales $0<u\le H$, $\gamma>0$.
There is a rational step vector $Z$ of norm $O(\gamma)$ with
equivariant jumps and simultaneous reflection symmetry, with
breakpoint denominators $O(H)$, whose local variations at all
contacts and on both sides agree with the integrated rules up
to $O(\gamma s)$ uniformly for $0<s<\rho$ with $\rho>0$ fixed
sufficiently small. In fact the variations are identically zero
for $Hs\le1/2$ and large $H$. The vector contributes zero to every
mean, first Fourier coefficient, contact value, Hilbert functional
and Clausen functional at every contact, separately for each $g$.
\end{lemma}

\begin{proof}
For an integer frequency $n\ge2$ choose distinct $m,l\in[12,35]$
in its residue class modulo $12$. Use the corrected term
\begin{equation}\label{iso:correct}
 \eta(g)(W(ns)+a W(ms)+b W(ls)),\quad W=W_\delta,\quad
 1+a+b=0,\quad 1/n+a/m+b/l=0 .
\end{equation}
The solutions are uniformly bounded and rational. All frequencies
exceed one. At a contact $t$, translation gives three dilates of
$B(s)=W(s+nt)$, continuous at zero since $d\nmid12$. For integral
$j\ge1$ we have $\mathcal H(B(j\,\cdot))=\mathcal H(B)$ and
$\mathcal M(B(j\,\cdot))=\mathcal M(B)/j$ by cotangent multiplication
and Fourier expansion, respectively. Hence all required quantities
vanish. The correction terms are constant on fixed neighborhoods
of all contacts.

Condition on the scale $u$ and on the shift $v$ in $\nu$.
Convolution with $k$ replaces $u$ by $ue^{-v}t$ with $t$ uniform
on $[0,1]$, so each nominal frequency is uniform on some $[0,U]$,
$U\ll H$. Round up to the first integer at least two in the
prescribed class, moving by at most $14$. As a function of $n$,
$W(a t_{c,g}\pm ns)$ has $O((U+14)s)$ jumps on $[0,U+14]$ since
the initial shifts stay a fixed distance from the jumps of $W$.
Each affects a set of length at most $14$. Thus for $U\ge1$ the
average error is $O(s)$, and for $U<1$ it vanishes for small
$\rho$. Integration gives $O(\gamma s)$.

Before rounding each term is constant for $Hs<1$. Indeed the
shifts are multiples of $1/d$ and are not jumps, with frequencies
at most $H/d$, except for the shifts by thirds for $\delta(3)=-1$.
These stay at least $1/(3d)$ from the jumps and use frequencies
at most $H/(3d)$. Thus even after rounding there is no change for
$Hs\le1/2$ for large $H$. The finitely many coefficients of
corrected terms have total absolute value $O(\gamma)$. Approximate
them on the same support by rationals within $\gamma H^{-10}$ in
$\ell^1$. This preserves all exact equations, with variation error
absorbed by $O(\gamma s)$ for $Hs>1/2$. The norm and denominator
bounds follow from \eqref{iso:correct}.
\end{proof}

\smallskip\noindent\phantomsection\label{sec:increments}\emph{Positive increments near the contacts.}
In view of the radii $h$ and $\eta_j h$ in Lemma~\ref{lem:gaps},
the decrease at distance $s$ from the inactive contact must cover
the increase at distance $s/\eta_j$ from either active one. We
shall deduce the inequality \eqref{eq:margin} from positivity
of certain Laplace transforms by means of the following lemma.
For a function $G$ supported on $[0,\infty)$ write
$\mathscr L G(\sigma)=\int_0^\infty G(t)e^{-\sigma t}\,\dd t$.
\begin{lemma}\label{lem:smooth}
Let $G$ be continuous, vanish for $t\le0$, be positive for all
sufficiently small $t>0$ and have a strictly positive finite limit
at infinity. If $\mathscr L G(\sigma)>0$ for all $\sigma>0$,
there is a compactly supported probability measure $J$ on
$[0,\infty)$ such that $J*G>0$ on $(0,\infty)$. The same $J$
may be used for any given finite family of such functions.
\end{lemma}
\begin{proof}
The idea is to replace the exponential in the Laplace transform
by a power of a linear function. Fix $a>0$ with $G>0$ on $(0,a]$.
We claim that for all sufficiently large integers $m$ we have
\[
 I_m(x)=\int_0^x(1-u/x)^m G(u)\,\dd u>0\qquad(x>0).
\]
Set $\sigma=m/x$. Substitution of $v=\sigma u$ gives
\[
 |\sigma I_m(x)-\sigma\mathscr LG(\sigma)|
 \le\|G\|_\infty\int_0^\infty
  \big(e^{-v}-(1-v/m)_+^m\big)\,\dd v
 =\frac{\|G\|_\infty}{m+1}.
\]
The function $\sigma\mathscr LG(\sigma)$ extends continuously
to $0$ with value $G(+\infty)>0$, so this suffices on every
bounded range of $\sigma$. For $x>a$ the positive contribution
from $[a/4,a/2]$ is at least $c(1-a/(2x))^m$, while the absolute
contribution from $[a,x]$ is at most
$\|G\|_\infty(1-a/x)^m/\sigma$. Their ratio, tail to first term,
is $O(e^{-a\sigma/2}/\sigma)$. This treats large $\sigma$, and
$x\le a$ is immediate.

Normalize $s^m\mathbf1_{[0,T]}(s)\,\dd s$ to a probability measure.
Its convolution with $G$ is positive for $0<x\le T$ by the claim.
Choose $b$ with $\inf_{[b,\infty)}G>0$. For $x>T>b$ the mass on
$[0,T-b]$ samples only this positive tail and tends to one as
$T\to\infty$ with $m$ fixed. Thus a sufficiently large $T$
works, and both $m$ and $T$ can be chosen for a finite family.
\end{proof}

We need a common function obtainable from every auxiliary character
by the convolutions allowed in Lemma~\ref{iso:round}. For
$\lambda\in\mathcal S\cup\{1\}$ put
\[
 G_\lambda=k*k*F_\lambda/\mu_\lambda,\qquad
 \mu_\lambda=-\frac1{d_\lambda}
 \sum_{a=1}^{d_\lambda}a\theta_\lambda(a)
 =\frac{\sqrt{d_\lambda}}{\pi}L(\theta_\lambda,1)>0.
\]
The last identity follows by summing the Fourier series
\eqref{eq:wcoeff} at zero, where $W_{\theta_\lambda}=0$.
Indeed $\mu_\lambda$ is the mean of that periodic function, so
$k*F_\lambda(y)=\mu_\lambda+O(e^{-y})$ as $y\to\infty$, by uniform
averaging from zero to a constant multiple of $e^y$. Since
$G_\lambda'=k*F_\lambda/\mu_\lambda-G_\lambda$, both $G_\lambda-1$
and $G_\lambda'$ are $O((1+y)e^{-y})$ at infinity.
The derivatives are continuous, supported on $[0,\infty)$,
positive just to the right of zero by the initial constant value
of $F_\lambda$, and have integral one.

Let $P_0$ be the cumulative integral of the convolution of the
$23$ derivatives $G_\lambda'$ for $\lambda\in\mathcal S$, and put
$Q_0=P_0*G_1'$. By absolute integrability we may place the integral
on any factor, replacing its derivative by $G_\lambda$. Both
functions vanish for $y\le0$, are positive immediately thereafter
and tend to one with exponentially small errors, by the derivative
bounds. By \eqref{iso:laplace} we have $\mathscr L P_0(\sigma)>0$
for $\sigma>0$ and
\[
 \mathscr L Q_0(\sigma)=\mathscr L P_0(\sigma)D(\sigma),\qquad
 D(\sigma)=\mathscr L G_1'(\sigma)
          =\frac{L(\chi,\sigma)}{\mu_1(1+\sigma)^2}.
\]
We have $D(0)=1$. On the positive axis $D$ is strictly positive
except possibly at $1/2$, by the zero location used in
Lemma~\ref{iso:twists} and the functional equation with sign $+1$.
In particular $D(1/2)\ge0$ by continuity.

Delay the common increase by $a=\log100$. For each type $j$ put
\[
 R_j(y)=B_jP_0(y-a)+C_jK_0Q_0(y)-A_jP_0(y-a-\log\eta_j).
\]
Since $100\eta_j>1$, only $Q_0$ contributes near $0$ on the right.
For a single sufficiently large $K_0>0$ we have
\begin{equation}\label{eq:posratio}
 \frac{\mathscr L R_j(\sigma)}{\mathscr L P_0(\sigma)}
 =e^{-a\sigma}\big(B_j-A_j\eta_j^{-\sigma}\big)
                 +C_j K_0 D(\sigma)>0\qquad(\sigma>0).
\end{equation}
Indeed \eqref{eq:budget} gives strict positivity of the first term
on a neighborhood of $[0,1/2]$. Farther right it decays exponentially
while $D$ is positive and asymptotic to $\mu_1^{-1}\sigma^{-2}$.
Also $R_j(+\infty)=B_j+C_jK_0-A_j>0$.

Apply Lemma~\ref{lem:smooth} to $P_0$ and all three $R_j$.
Put $P=J*P_0$, $Q=K_0 J*Q_0$. For $t>0$ define
\begin{align*}
 T(t)&=\int_{-\infty}^{\log t} P(y-a)\,\dd y,\\
 T_j^*(t)&=\int_{-\infty}^{\log t}
                 \big(B_jP(y-a)+C_jQ(y)\big)\,\dd y.
\end{align*}
Then $T=0$ on $t\le100$, is strictly increasing beyond $100$,
and $T(t)=\log t+c+O(t^{-1/2})$ at infinity for a real $c$.
Moreover
\begin{equation}\label{eq:margin}
 T_j^*(t)-A_jT(t/\eta_j)=\int_{-\infty}^{\log t}(J*R_j)(y)\,\dd y
 \ \ge\ c_1\log t\qquad(t\ge 2)
\end{equation}
for some $c_1>0$. The difference vanishes for $t\le1$ and is
strictly positive for $t>1$. The uniform bound follows by the
positive limits of $J*R_j$ at infinity and continuity on compact
subintervals of $t>1$.

To realize $J_g(P(y-a),Q(y))$, use \eqref{iso:mask}. Each
nontrivial mode can supply both functions by Lemmas~\ref{iso:rules}
and~\ref{iso:round}, since placing the cumulative integral on its
own factor $G_\lambda'$ gives $F_\lambda*k$ convolved with a finite
signed measure on $[0,\infty)$. The trivial mode supplies only
$Q$ in the common direction, by placing the integral on $G_1'$
in $Q_0$. Thus no nonvanishing of $L(\chi,1/2)$ has been assumed.

Put $L=\log H$, $\gamma=L^{-2}$ and $\Delta=\gamma/L=L^{-3}$.
Integrate the rules for $J_g(P(y-a),Q(y))$ at $y=\log(us)$ over
$1\le u\le H$ with weight $\Delta\,\dd u/u$. Since the kernels
vanish on the negative half-line, at distance $s<1$ the increments
are $A_j\Delta T(Hs)$ at either active contact and
$-\Delta T_j^*(Hs)$ at the inactive one. The scale measure has
mass $\gamma$, so Lemma~\ref{iso:round} realizes these variations
on $0<s<\rho$ with errors $O(\gamma s)$, with no change for
$Hs\le1/2$.

There is a small difficulty at the very first jumps. The function
$T(Hs)$ is zero up to $s=100/H$, so even the small error in
Lemma~\ref{iso:round} could give the wrong sign there. We can
insert a single jump, with the same sign and size at every contact,
by M\"obius inversion. Fix $R>100$ independently of $H$, take an integer $N_*>3R$,
and choose $n$ divisible by $12\operatorname{lcm}(1,\ldots,N_*)$
with $2H\le fn\le3H$. This is possible for all sufficiently
large $H$.
Put $s_0=1/(fn)$. For a positive rational $\epsilon_H\asymp H^{-1/2}$
add the function
\begin{equation}\label{eq:tiny}
 -\epsilon_H\sum_{r\le N_*}\mu(r)\chi(r)\,W_\chi(ns/r)
\end{equation}
in every embedding, with the exact two-frequency corrections
described above applied to each term. In a small fixed neighborhood
of each contact the corrections have zero variation and $n/r$ is a
multiple of $12$. On either side at distance $s$ with $Hs\le R$,
the unscaled sum of the variations is
\[
 \sum_{m\le fns}\sum_{r\mid m}\mu(r)\chi(r)\chi(m/r)
     =\mathbf1_{s\ge s_0}.
\]
Use outward limits at jump points. Here the identity for the
left side of a contact uses the symmetry of $W_\chi$. Thus the
adjustment is $-\epsilon_H$ on $[s_0,R/H]$, zero before
$s_0$ and $O_R(\epsilon_H)$ everywhere. In particular it dominates
the rounding error $O_R(\gamma/H)$ throughout $[s_0,R/H]$.

\subsection{Decomposition into scalar rows}\label{sec:tracker}
We can now meet both the arithmetic condition on the average and
the gain condition on the individual rows.

\begin{proposition}\label{track:main}
For some common $b\ge6$ there are $b$ separated scalar rows at
each embedding as in Theorem~\ref{thm:rows}, with $N_g\ge4b+10$
and satisfying \eqref{eq:gain}. Their averages $D_g$ are rational
step functions with rational breakpoints satisfying
\eqref{iso:equiv} and
\begin{equation}\label{eq:ratfinal}
 S(D):=\sum_{g,c}a_{g,c}M_{c,g}(D)\in(4d_f/f)\Q .
\end{equation}
\end{proposition}

\begin{proof}
Fix $0<\delta<\log\mathcal G/16$. In each type $i=X,Y,Z$ we
allow a loss of less than $\delta$ in the gain of Lemma~\ref{fr:rows}.
Write $\eta=\eta_i$ and use the local coordinates of Subsection~\ref{sec:orders}.

\smallskip\noindent\emph{Continuous averages.}
Let $\mathbf m_*$ be the value of $\mathbf m=(m_0,m_\alpha,m_\beta)$
on the given mixture. If necessary add a fixed row from
Lemma~\ref{lem:gaps} with arbitrarily small weight, so at least
one row takes value $2$ at $\beta$. Give these main rows $D_j$
nearby positive rational weights $p_j$ of sum one. We shall keep
$\mathbf m_*$ exact while smoothing the average.

In an open interval of strict slack of each row choose nine smooth
bumps with invertible matrix of integrals against the six moment
densities and the three logarithmic kernels. Indeed, a relation
extends by analyticity to an adjacent contact, where first the
pole and then the logarithmic singularity force the corresponding
coefficients to vanish.
Continuing across all three contacts leaves the independent
trigonometric densities, so nine independent evaluation columns
can be approximated by bumps.

Fix $\rho>0$ small enough for Lemmas~\ref{lem:gaps} and~\ref{iso:round},
with the $4\rho$-neighborhoods of the contacts disjoint, all rows
constant there and all nine bumps for each row, outer endpoints and fixed intervals
of Lemma~\ref{lem:gaps} outside them.
At distance $s\le\rho$ from a contact $a$, prescribe
$D_j(a)-\kappa s^2$ with $\kappa>0$ small.
Outside the three neighborhoods of radius $\rho$, average
translates of the following step function.
Give it level $D_j(a)-\kappa\rho^2$ within $2\rho$ of each $a$,
and elsewhere move the levels of $D_j$ slightly towards the
midpoints of their allowed ranges. Translate uniformly in a short
interval about zero of radius below $\rho/2$, so the traces match
and the nine bumps stay in their intervals of slack.

For each translate restore the six moments and prescribe
$\mathbf m(D_j)+\mathbf m_*-\sum_l p_l\mathbf m(D_l)$ using the
nine bumps. The required changes are uniformly small for close
weights, small $\kappa$ and short translations. Indeed the local
quadratic changes are even and cancel the double poles in the
slope integrals, and elsewhere $L^1$ control suffices. Thus the
corrections are uniformly small and continuous in the translation,
the active slopes remain positive, $|z_2|$ stays bounded away
from zero and the loss in gain is less than $\delta/3$. There is
uniform strict slack on the complement.

The resulting average $V$ has the six moments, $\mathbf m(V)=\mathbf m_*$
and rational contact values. Principal values commute with averaging
by local symmetry. Uniform averages of translated steps are piecewise
linear. Hence $V$ is continuous with derivative of bounded variation
and $\widehat V(j)=O(|j|^{-2})$ for $j\ne0$.

\smallskip\noindent\emph{Arithmetic approximation.}
Transport the three averages back to the original circles.
The reflected symmetry holds by construction, and \eqref{fr:cost}
gives \eqref{iso:weighted}. Take $H$ through large perfect squares,
apply Lemma~\ref{iso:approx} with $X=\sqrt H$ and add the
\hyperref[sec:increments]{local corrections}, including \eqref{eq:tiny}
with $\epsilon_H=H^{-1/2}$. The rational equivariant step vector $D$ retains
the six moments and contact values of $V$ and satisfies \eqref{eq:ratfinal},
since the corrections preserve all logarithmic integrals of $D^0$.

Locally write $D(s)=D_g(t_1+\varepsilon_g s)$.
With $L=\log H$, $\gamma=L^{-2}$ and $\Delta=L^{-3}$,
we have $\|D-V\|_\infty=O(\gamma)$. At distances $s<s_0$
from each contact the contact value persists, where
$1/(3H)\le s_0\le1/(2H)$. For $s_0\le s<\rho$, using outward limits,
\[
 \begin{aligned}
 D(a\pm s)&=-\kappa s^2+A_i\Delta T(Hs)+e_{a,\pm}(s)
                                  &&(a=0,\alpha),\\
 D(\beta\pm s)&=D(\beta)-\kappa s^2-\Delta T_i^*(Hs)+e_{\beta,\pm}(s).
 \end{aligned}
\]
All errors are $O(\gamma s+L^{-10})$ by Lemma~\ref{iso:round}
and $\|D^0-V\|_\infty=O(L^{-20})$. Up to $s=A/H$, $A=100$,
they are $-\epsilon_H+O(H^{-1})$ since $D^0$ is constant there.

\smallskip\noindent\emph{Short gaps.}
The active increments need to be covered from above. Put
$w=L^{-7/2}$, so $\gamma^2=o(w)$ and $w=o(\Delta)$.
Use small rows $P_h$ of Lemma~\ref{lem:gaps} with rational weights
and radii $A/H\le h<\rho$. Choose their cumulative mass $U(s)$
for $h\le s$ to satisfy
\[
 U(s)=A_i\Delta T(Hs)+w+O(H^{-2})\qquad(A/H\le s\le\rho).
\]
Indeed we can approximate the increasing continuous expression
by a nondecreasing rational step function constant just before
$\rho$. Take its jumps as weights, starting from zero before $A/H$.
Their sum $m=U(\rho)=O(\gamma)$ can be taken from a main row
of fixed weight with $D_j(\beta)=2$, preserving the average at
$\beta$. Write $P=1-m$ for the remaining main mass.

Start each main row at its contact values on the three neighborhoods.
The excess of the average over $D$ is
\[
 d_{a,\pm}(s)=
 \begin{cases}
 U(s)-D(a\pm s),&a=0,\alpha,\\
 D(\beta)-D(\beta\pm s)-U(s/\eta),&a=\beta .
 \end{cases}
\]
It vanishes before $s_0$. At active contacts it is
$\epsilon_H+O(H^{-1})$ for $s_0\le s<A/H$, and thereafter
\[
 d_{a,\pm}(s)=\kappa s^2+w+O(\gamma s+L^{-10})>0,
\]
since $\kappa s^2-O(\gamma s)\ge-O_\kappa(\gamma^2)$.
At $\beta$ it is positive for $s_0\le s<\eta A/H$ by
$T_i^*\ge0$ and the initial error estimate. Beyond this point
\eqref{eq:margin} gives the lower bound
$c_1\Delta\log(\eta A)-w-O_\kappa(\gamma^2)>0$, since $\eta A>2$
and $U(s/\eta)\le A_i\Delta T(Hs/\eta)+w+O(H^{-2})$ even for
$s/\eta\ge\rho$.

As $d_{a,\pm}/P=\kappa s^2+O(\gamma)$ lies in $[0,1)$, we
can subtract it in every main row. Do so throughout the inactive
neighborhood, but near the active contacts only for $s\ge h_N$,
where $h_j=2^jA/H$ and $h_N\le\gamma<h_{N+1}$. Compared with
the quadratic profile the cotangent errors are $O(\gamma L+s_0^2)$,
and the error in either active slope is
\[
 \ll \gamma+\int_{h_N}^{\rho}
       \frac{w+\gamma s}{s^2}\,\dd s
 \ll \gamma+w/\gamma+\gamma\log(1/\gamma)=o(1).
\]
Closer to an active contact the double pole makes such a
subtraction too costly for the main rows. We use the small
rows instead, balancing the singular cotangent moment in each.

Fix an active contact and omit its subscript. Split $(0,h_N)$
into $B_j=[h_j,h_{j+1})$, $0\le j<N$, extending $B_0$ down to
zero. For $2\le k\le N+1$ let $\mathcal I_k$ consist of the small
rows with $h_k\le h<h_{k+1}$. Each group has mass
$\asymp\Delta$ since $h_{N+2}<\rho$ and $T(2y)-T(y)$ is positive
continuous on $[A,\infty)$ with limit $\log2$. Let $\mathcal I_{N+2}$
be the main rows. On each band $\int_{B_j} d_\pm(s)\cot(\pi s)\,\dd s
\asymp w$ on both sides, whereas their cumulative difference satisfies
\[
 S_j=\int_0^{h_{j+1}}(d_+-d_-)\cot(\pi s)\,\dd s
       \ll H^{-1}+\gamma^2+L^{-9}=o(w).
\]
Indeed $d_\pm\sim w$ uniformly on $[h_0,h_N)$ and their common
terms cancel, leaving $O(\gamma s+L^{-10})$. On $[s_0,h_0)$
the cotangent has bounded integral and the difference is $O(H^{-1})$.

On $B_j$ give $\mathcal I_{j+3}$ a constant fraction of $d_+$ if
$S_j>0$ or of $d_-$ if $S_j<0$, chosen to have signed integral
$S_j$. This is possible since $|S_j|=o(w)$. Give nothing if
$S_j=0$, and in all cases give $\mathcal I_{j+2}$ the rest, of signed
integral $-S_{j-1}$ with $S_{-1}=0$. Divide each share by its
recipient mass and subtract it in every row of the group.
Thus $\mathcal I_2$ receives zero signed integral, and for $3\le k\le N+1$
the two contributions to $\mathcal I_k$ cancel since they are
$S_{k-3}$ and $-S_{k-3}$ before division by the same mass.
The main rows receive $O(w)$ only on $B_{N-1}$, at additional
slope cost $O(w/\gamma)=o(1)$.

Do this at both active contacts. In each affected small row the
subtractions are $O(w/\Delta)=o(1)$, supported inside the gaps at
$h/(48A)\le s\le h/2$. Indeed $4h_j\le h<16h_j$, and on the
extended first band $s\ge s_0\ge1/(3H)$ wherever we subtract.
The active slopes change by $o(h^{-1})$ by integration against
$O(s^{-2})$. The singular cotangent contributions cancel exactly,
so all six moment errors and the changes in $z_2$ are $o(h)$.
Restore the six moments using the fixed minor of Lemma~\ref{lem:gaps}.
The changes to the interval heights are $o(h)$, preserving the
positive coefficients and \eqref{track:smallgain}.

\smallskip\noindent\emph{Matching the complement.}
Replace each main translation average by equal-weight Riemann
sums of mesh tending to zero, approximating the smooth corrections
uniformly by steps. Choose one translate per cell with outer
endpoints distinct from all previously chosen ones, excluding
only finitely many choices. Each translate has rational weight
$o(1)$. On the complement the total average tends uniformly to $V$.
Indeed each translated step has boundedly many discontinuities as
a function of the translation, the correction coefficients are
continuous and the small rows have mass $O(\gamma)$.

Add the discrepancy from $D$ on this complement, divided by $P$,
to each main row. Uniform strict slack permits this. The six
moment errors are uniformly $o(1)$ and have weighted sum zero
since $D$ and the small rows have exact moments. Correct them
using the same fixed minor as for the small rows. By linearity
the corrections sum to zero pointwise with these weights. They
cost $o(1)$ in the active slopes and $z_2$ and leave uniform slack.
Thus $D$ is a rational convex combination of fractional step
rows. The main gains tend to their translation averages and,
by \eqref{track:smallgain} and $h\ge A/H$, the small rows cost
$O(m(1+\log H))=o(1)$. Our loss in gain is below $2\delta/3$
for large $H$.

\smallskip\noindent\phantomsection\label{par:seven}\emph{Rounding and interpolation.}
Fix such an $H$ for all embeddings. Choose a common $b\ge6$
clearing the denominators of all weights and values of $D$,
and take $b$ copies in these proportions. We round the copies
without changing their sum $bD$.

On each interval of constancy subtract from each copy the lower
allowed level, $1$ inside the outer intervals and $-1$ outside.
The resulting $p\in[0,1]^b$ has integer sum $k$ and is a convex
combination of zero-one vectors of sum $k$, called states.
Indeed a vertex with fractional coordinates would have at least
two, allowing opposite variations. Cycling through the states
on arbitrarily short subintervals in these proportions approximates
the integrals against any finite set of continuous densities.
Integral coordinates stay fixed, in particular on common contact
neighborhoods, off which all our densities are bounded.

Each outer endpoint requires adjacent levels zero outside and one
inside. This already holds for small rows, as we changed them away
from the endpoints. At a main endpoint only the $r$ copies of a
single translate change outer intervals, with $r/b=o(1)$ as
$H\to\infty$. If $\zeta>0$ bounds the main slack from below on the
complement, the remaining main coordinates can absorb a change of
$\zeta(Pb-r)>r$ in either direction. Thus we can fix the $r$ levels
and all other integral coordinates and still achieve the required
integer sum by a state. Use such states on arbitrarily short adjacent
intervals. All other jumps have size at most one, so merging adjacent
equal levels gives the required interval structure.

On some interval every coordinate of $p$ is strictly between zero
and one. Indeed take a common interval of constancy inside one
of the fixed intervals of Lemma~\ref{lem:gaps}, where every small
row has a positive increment and all main rows have strict slack.
For each $j<b$ choose seven centers there, all centers distinct.
At each center prescribe an up jump of copy $j$ and a down jump
of copy $b$. There are states $A,B$ differing by just this exchange
since $0<k<b$. In a window of length $\ell$ centered there use
$A,B$ for lengths $\tau\ell$ immediately before and after the
center. For fixed sufficiently small $\tau>0$ the vector
$(p-\tau(A+B))/(1-2\tau)$ still lies in the cube and has sum $k$.
Fill the rest of the window with states averaging to it. This
preserves each mean on the window, so the error against a smooth
density is $O(\ell^2)$ by subtracting its value at the center.
Take $\ell$ small enough for disjoint windows and the mesh elsewhere
and forced lengths at endpoints small enough for total errors
$O(\ell^2)$ in the six moments, active slopes and $z_2$.

Write the provisional quotients of \eqref{ta:scalar} as
\[
 Y_j^0=C_j P_j^0\quad(j<b),\qquad
 Y_b^0=C_b\bigg/\prod_{j<b}P_j^0 ,
\]
where $P_j^0$ is the fixed monic polynomial with roots the seven
prescribed $u$-coordinates. The $C_j$ are regular and nonzero
near all centers. By \eqref{ta:values} the six moments are
equivalent, for mean close to one, to
\[
 Y(\ii)=-1,\quad Y'(\ii)=0,\quad Y(q)=Y(c)=1,\qquad
 q=r(\alpha),\quad c=r(\beta).
\]
Indeed the first value fixes the mean modulo two and $H_0$.
For $j<b$ impose these conditions on $Y_j=C_jP_j$ by adding to
$P_j^0$ a real polynomial of degree at most five, by Hermite
interpolation at $\pm\ii,q,c$. The coefficients added are
$O(\ell^2)$. Indeed the data for $Y_j^0$ have errors $O(\ell^2)$
by \eqref{ta:values}. Dividing by $C_j$ preserves this bound
since $1/C_j=P_j^0/Y_j^0$ and its required derivatives are bounded
at the fixed nodes.

We may further add $\lambda_j W$ to each $P_j$, where
$W=(1+u^2)^2(u-q)(u-c)$ and $|\lambda_j|<\ell^2$.
The seven simple roots move by $O(\ell^2)$ and stay real within
the reserved lengths $\tau\ell$. The means remain close to one.
Move the opposite jumps of copy $b$ with them, so this copy
inherits the six moments from the unchanged sum.
The changes in slopes and $z_2$ are $O(\ell^2)$, so positivity
persists and the total loss is less than $\delta$ for small $\ell$.

Choose the $\lambda_j$ algebraically independent over the countable
field generated over $\Q$ by the coefficients of the $C_j,W$ and
the fixed parts of the $P_j$, successively avoiding countable sets.
If $i<j$ and $Y_i(v)=\pm1$ at a real $v\ne q,c$, then $v$ is
algebraic over this field with $\lambda_i$ adjoined, since $Y_i$
is nonconstant. For $j<b$, $Y_j(v)=\pm1$ would determine $\lambda_j$
as $W(v)\ne0$. For $j=b$ it would determine any $\lambda_k$
with $k<b$, $k\ne i$, after adjoining all the other parameters,
since $Y_b=C_b/\prod_{k<b}P_k$ and no mobile root cancels.
Both are impossible, proving separation.

Return to the original coordinates, reflecting rows and contacts
together for $\varepsilon_g=-1$ as in Subsection~\ref{sec:two-active}.
All conditions persist and $N_g\ge7(b-1)\ge4b+10$ by the
prescribed exchanges. The average of $\log|z_2|$ over all $64b$
rows exceeds $\log\mathcal G/16-\delta>0$ since each residue class
has one $X$, one $Y$ and fourteen $Z$'s.
\end{proof}

\begin{proof}[Proof of Proposition~\ref{thm:binary} assuming Theorem~\ref{thm:rows}]
For $f=3,4,8,24$ use Lemma~\ref{sec:small}. Otherwise apply
Proposition~\ref{track:main}. The net jump at $t$ equals
$b\Delta D_g(t)$, so only rational angles survive cancellation.
Take $l$ divisible by $2,f$, the modulus $q$ of
Subsection~\ref{sec:inactive-isolation}, all breakpoint denominators
and the moduli in \eqref{iso:equiv}. For a unit $h\bmod l$ with
$\chi(h)=1$ and image $g$ in $G$, \eqref{iso:equiv} gives
$\tau_h A_{j,1}=A_{j,g}$ for $j=0,b$, where
$\tau_h(\zeta_l)=\zeta_l^h$. As $E\subset\Q(\zeta_l)$, restriction
from $\operatorname{Gal}(\Q(\zeta_l)/K)$ onto $G$ is surjective.
Its kernel fixes the two polynomials at the identity, giving
precisely the required conjugates. Their coefficients are
algebraic integers by \eqref{eq:unmatched}.

The degrees agree since the jumps sum to zero. The leading
coefficients are roots of unity with quotient one, since
\[
 \sum_{0<t<1}t\,b\Delta D_g(t)=bD_g(0)-b\int_0^1D_g(t)\,\dd t
                         \in\Z .
\]
Theorem~\ref{thm:rows} now gives $Q\in\mathcal O_E[x,y]$ with
$m(gQ)=n\sum_c a_{g,c}M_{c,g}(D)>0$. The product $P$ of $\sigma Q$
over all embeddings of $E$ has Galois-invariant algebraic integer
coefficients and positive degree in each variable. By
\eqref{eq:normformula} and \eqref{eq:ratfinal},
$m(P)=2nS(D)\in\Q_{>0}d_f$.
\end{proof}

\section{Simultaneous realization of scalar rows}\label{sec:realization}

We prove Theorem~\ref{thm:rows}. Each embedding already gives
a product of linear factors $G_i$ with the desired edge quotient.
The difficulty is to realize them simultaneously by one
polynomial over $\mathcal O_E$. A small perturbation of the
intermediate coefficients will make the modulus on the negative
imaginary $t$-axis strictly larger than on the positive one
away from the contacts. We use this inequality twice. It allows
us to introduce common factors in the edges to meet the arithmetic
conditions of Subsection~\ref{sec:three}. It also allows us to
add a reciprocal term after rounding in Subsection~\ref{sec:round},
thereby recovering a polynomial real in the coordinates $u,t$.

\subsection{A perturbation fixing the edges}\label{sec:lift}
Write $\mathcal O=\mathcal O_E$, $d=|\Sigma|$ and $\lambda$ for Haar
probability measure on $\T$. For the three given roots of unity put
\[
 \mathcal C=\prod_{i=1}^3(1+\rho_i x),\qquad
 \kappa=\rho_1\rho_2\rho_3,\qquad
 U=\mathcal C(1+y),\qquad V=x^2(y-1),\qquad Z=V/U.
\]
The forms $U^{b-j}V^j$ are defined over $\mathcal O$ even though
the active contacts depend on the embedding. At a fixed embedding,
usually suppressed, order the images as $\rho,\rho',\rho''$
with the inactive one last. In \eqref{ta:notation} take
$X=\rho x$, $e(-\alpha)=\rho'/\rho$, $e(-\beta)=\rho''/\rho$.
Thus for $u=\ii(1-X)/(1+X)$ and $t=a(y-1)/(y+1)$ we have
\[
 \begin{gathered} A=(1+\rho x)(1+\rho'x),\quad I=1+\rho''x,\quad
 \nu^{-1}=-4(\rho'-\rho)^2=\rho^2a_0,\\
 a=\frac{x^2}{\nu A^2},\quad Z=\xi t,\quad \xi=\nu A/I .\end{gathered}
\]
On the open arcs of $\T$ between contacts take $0\le w<\infty$ and put
\[
 \begin{gathered}
 s=|\mathcal C|,\quad\phi=x^2s/\mathcal C,\quad
 Z^\pm=\pm\ii\phi w,\quad p^\pm=p(x,Z^\pm),\\
 \vartheta=\arctan w,\quad
 \theta=\frac{w}{1+w^2},\quad \eta=\frac{1+s^2w^2}{1+w^2},
 \quad B=s\theta\eta .
 \end{gathered}
\]
Here $\eta\ge s^2/64$ since $s\le8$, and $\phi^2=\bar\kappa x$,
so $\phi$ is smooth up to each end of the arc. We use one-sided
limits there and normalize a polynomial of $Z$-degree $b$ by
$\cos^b\vartheta$ at $w=\infty$. Since $\phi/\xi=as>0$, the ray
$t=-\ii v$ for $v>0$ gives $Z=Z^-$ with
\begin{equation}\label{tr:curve}
 w=v|\xi|=v|\nu A|/|I|,
\end{equation}
tending to zero at either active contact and to infinity at the
inactive one.

Write $R=U^b p(x,Z)$, $p=\sum_{j=0}^b C_j(x)Z^j\in\C[x,Z]$.
For this section only let $A_0,A_b$ denote the \emph{full} edges,
including common factors.
Throughout, they have constant term one, common
degree $N$, common leading coefficient $\gamma$ and roots on
$\T$ away from the contacts. Until we make them integral, $N$
and $\gamma$ may vary with the embedding. By reciprocity of the
edges, $\gamma x^N\bar R(1/x,y)=U^b p^\#$ has the same edges, where
\begin{equation}\label{tr:star}
 p^\#=\gamma\bar\kappa^b x^{N-3b}
       \sum_j\bar C_j(1/x)(\kappa Z/x)^j,\qquad
 (p^\#)^\pm=\gamma\bar\kappa^b x^{N-3b}\overline{p^\mp}.
\end{equation}
Bars on polynomials conjugate coefficients. The second identity
uses $(\kappa/x) Z^\pm=\overline{Z^\mp}$. We allow negative powers
of $x$ in $p^\#$.

Our aim at this stage is to obtain
\begin{align}
 &p=p^\#\quad\text{at the contacts as polynomials in }Z,\label{tr:phase}\\
 &\mathcal P_p(x,-\ii v)\ne0\quad (|x|\le1,\ v>0),\qquad
       \mathcal P_p(x,t)=I^b p(x,\xi t),\label{tr:disk}\\
 &|p^-|\ge(F^{2/b}+G^{2/b}w^2)^{b/2},\qquad
       |p^+|\le (1-c B)|p^-| ,\label{tr:lower}
\end{align}
for some $c>0$ and continuous weights $F=|C_0|>0$, $G>0$.
These properties pass to products, with degrees added and weights
multiplied, by H\"older's inequality with exponents $b/b_i$ for
factors of degrees $b_i$ summing to $b$. By \eqref{tr:disk}
as $v\downarrow0$ and Hurwitz's theorem, $I^bC_0$ is zero-free in
the open disk since $C_0(0)=1$. Hence $\int\log F\,\dd\lambda=0$.

Denote the rows here by $D_i$, their up jump counts by $d_i$ and
put $N=\sum_i d_i$. The starting product is
\[
 p^0=\prod_i L_iG_i(u,Z/\xi),\qquad
 L_i=\frac{(1+X)^{d_i}}{\mathcal C G_i(\ii,0)},\qquad
 U^b p^0=(1+X)^N(1+y)^b\prod_i\frac{G_i(u,t)}{G_i(\ii,0)}.
\]
Indeed, writing $G_i=P_i+B_it$, Lemma~\ref{ta:branch} and its proof
give degrees $d_i-1,d_i-2$ for $P_i,B_i$ respectively. At
$u=q,c$, the second active and the inactive point respectively,
the orders of $P_i$ are $1,1$, those of $B_i$ are $2,0$ and
those of $\xi$ are $1,-1$. This cancels both simple poles of $L_i$
in $L_iP_i,L_iB_i/\xi$. At $X=-1$ the orders of $L_i,\xi$ are
$d_i-1,1$ and $u$ has a simple pole. Thus both coefficients are
polynomials nonzero at all contacts. Their other zeros on $\T$
correspond respectively to zeros and poles of $M_i$.

The edges come from $G_i(u,\mp a)$, so their roots are precisely
the up and down jumps, with multiplicities. Their common leading
coefficient is $\rho^N\prod_i\overline{G_i(\ii,0)}/G_i(\ii,0)$.
Since the $G_i$ are real, $(p^0)^\#=p^0$. At zero, $p^0(0,0)=1$
and Lemma~\ref{ta:branch} gives
\begin{equation}\label{ta:gain}
 [Z^b]p^0(0,Z)=\prod_i\frac{-1}{\nu M_i(\ii)}
        =\rho^{2b}\prod_i\frac{-z_2(D_i)}{2}.
\end{equation}

To break the equality of the ray moduli while fixing the edges put
\[
 D_*=(x^4-\mathcal C^2 Z^2)/4,\qquad J=4\mathcal C D_*,
 \qquad W=(b-1)p^0_Z-Zp^0_{ZZ},\qquad
 T=-\ii\bar\kappa x^{-5}W .
\]
We seek $p=p^0+\delta JQ$ with $p-p^\#=2\delta JT$, $\delta>0$.
Indeed $J$ vanishes at the contacts and on $Z=\pm x^2/\mathcal C$.
For $Q=\sum_{j=0}^{b-2}Q_j Z^j$ we have $(JQ)^\#=J\sum_jQ_j^* Z^j$ by
\eqref{tr:star}, where
\[
 Q_j^*=\gamma\bar\kappa^{b-j+1}x^{m_j}\bar Q_j(1/x),\qquad
 m_j=N-3b-j-11\ge1 .
\]
Here $\bar J(1/x,\kappa Z/x)=\bar\kappa x^{-11}J$ and $N\ge4b+10$.
Since $[Z^j]W=(j+1)(b-1-j)[Z^{j+1}]p^0$, reciprocity gives
$T_j^*=-T_j$ for $T_j=[Z^j]T$. Solve $Q_j-Q_j^*=2T_j$ by
taking twice the terms of $T_j$ of degree greater than $m_j/2$
in $x$ and the middle term once if present. Thus $Q_j\in x\C[x]$,
so \eqref{ta:gain} is unchanged.

Let $P(z)=p^0(x,\phi z)$, $W_P=(b-1)P'-zP''$. As
$s\phi=\bar\kappa\mathcal C/x$, we have
$(JT)^-=-\ii s(1+s^2w^2)W_P(-\ii w)$. Expanding
$|p^-|^2-|(p^\#)^-|^2$ gives
\[
 |p^-|^2-|p^+|^2
 =4\delta s(1+s^2w^2)\Im\big(W_P(-\ii w)\overline{P(-\ii w)}\big)
 +\delta^2s^2(1+s^2w^2)^2(|Q^-|^2-|Q^+|^2),
\]
where, up to phase, $P(z)=\prod_i(a_i+b_i z)$ with
$a_i=|L_i|P_i$, $b_i=|L_i|asB_i$ real. Their moduli are those
of the linear factors' coefficients, so they extend on each closed
arc with nonzero endpoint values. By separation at most one
of the $2b$ coefficients vanishes. Grouping terms of $W_P$ by
pairs leaves $a_i b_j+a_j b_i$ times the remaining factors, giving
\[
 \frac{\Im\big(W_P(-\ii w)\overline{P(-\ii w)}\big)}
      {w(1+w^2)^{b-2}}
 =\sum_{i<j}(a_i b_j+a_j b_i)^2
      \prod_{k\ne i,j}(a_k^2\cos^2\vartheta+b_k^2\sin^2\vartheta).
\]
If a coefficient vanishes, all pairs containing its index contribute
positively. Otherwise the nonzero ratios $a_i/b_i$ cannot be
pairwise opposite since $b\ge3$. Compactness gives a uniform
positive lower bound including both endpoints in $\vartheta$.
The odd polynomial $|Q^-|^2-|Q^+|^2$ has degree at most $2b-5$
and is $O(w(1+w^2)^{b-3})$. Thus for sufficiently small $\delta>0$
\begin{equation}\label{ta:difference}
        (|p^-|^2-|p^+|^2)/(1+w^2)^b\asymp\delta B .
\end{equation}
In particular $C_0,C_b$ do not vanish on the open arcs. Otherwise
the left side would be $O(w^2)$ at zero or $O(w^{-2})$ at infinity.
At the contacts the coefficients are unchanged and the normalized
modulus is nonzero for all $\vartheta$. Hence
$|p^-|\asymp(1+w^2)^{b/2}$, proving the ratio bound in \eqref{tr:lower}.

For fixed $v>0$, \eqref{tr:disk} holds initially by
Lemma~\ref{ta:branch}, since $G_i=B_i(t-M_i)$, all zeros of $B_i$
are real and $M_i$ maps the upper half-plane into itself.
On the open arcs $M_i$ is real where finite, and $P_i$ is
nonzero at every pole of $M_i$ there.
By \eqref{ta:difference} no boundary zero appears as we perturb.
At the contacts the cleared values are unchanged, nonzero multiples
of $C_0$ at the active points and $C_b$ at the inactive point.
The argument principle proves \eqref{tr:disk}. Letting $v\to\infty$
after division by $(-\ii v)^b$ gives $(\nu A)^b C_b$, so Hurwitz
gives interior nonvanishing also for $C_b$.

Take $G=(1-\eps)^b|C_b|$, prescribing $0<\eps<1$ before $\delta$.
At $\delta=0$ the squared modulus $\prod_i(a_i^2+b_i^2 w^2)$
has strictly positive intermediate coefficients. By the
arithmetic-geometric mean inequality on products with $j$ leading
factors these are at least $\binom bj |C_0|^{2-2j/b}|C_b|^{2j/b}$.
Replacing $|C_b|$ by $G$ makes every intermediate bound strict,
even if one coefficient vanishes. By compactness they persist
for the even part of $|p^-|^2$ under small perturbation.
The two extreme bounds hold directly and the odd part is nonnegative
by \eqref{ta:difference}. This proves \eqref{tr:lower}.

Write $\langle g\rangle=d^{-1}\sum_\sigma\int_\T g_\sigma\,\dd\lambda$.
By Jensen's formula, \eqref{ta:gain} and \eqref{eq:gain} we can take
$\eps$ so small that
\begin{equation}\label{tr:threshold}
 \langle\log G\rangle=-b\log2+b\log(1-\eps)
       +d^{-1}\sum_{\sigma,i}\log|z_2(R_{\sigma,i})|>-b\log2 .
\end{equation}

\subsection{Weighted approximation over a CM field}\label{sec:three}
The values of a polynomial over $\mathcal O$ at a root of unity
are constrained by its conjugates. For the minimal polynomial
$H_\zeta$ of $\zeta$ over $E$, put
\[
 \langle g\rangle_\zeta=
 \frac1{d\deg H_\zeta}\sum_{\sigma\in\Sigma}
       \sum_{\sigma H_\zeta(z)=0}g_\sigma(z).
\]
These orbit means tend to the Haar mean $\langle g\rangle$ as the
order $q$ of $\zeta$ tends to infinity, uniformly on compact families
of continuous tuples. Indeed, a fixed cyclotomic field of conductor
dividing $f_0$ contains the intersections of every $\sigma E$
with the union of the cyclotomic fields, by finite dimensionality.
Each intersection is a finite extension
of $\Q$, with a basis contained in a single cyclotomic field,
and we can take a common field for the finitely many embeddings.
The orbit at each embedding is a union of classes of units modulo
$q$ prescribed modulo $a=(q,f_0)$, since units equal to one modulo
$a$ lift to units equal to one modulo $f_0$. For fixed $j\ne0$
inclusion-exclusion in the sum of $e(jv/q)$ over each such class
leaves only divisors $l\mid q$ with $q/\operatorname{lcm}(l,a)\mid j$.
Thus $q/l\mid f_0 j$, and the sum is $O_{f_0,j}(1)$. Since orbit
sizes are at least $\varphi(q)/[E:\Q]$, trigonometric approximation
and a finite net suffice.

\begin{lemma}\label{lem:cover}
Let $g$ vary in a compact family of real continuous tuples with
strictly positive Haar and orbit means. For any tuple $P_\sigma$
of complex polynomials of degree at most $M$, there is a single
$P\in\mathcal O[x]$ of degree at most $M$ such that
\begin{equation}\label{tr:cover}
 |P_\sigma(x)-\sigma P(x)|\le C(1+M)e^{-cL}e^{Lg_\sigma(x)}
       \qquad(x\in\T,\ M\ge CL,\ L\ge1)
\end{equation}
with $c,C>0$ depending only on $E$ and the family.
\end{lemma}

\begin{proof}
Fix $g$. Write $\gamma_\sigma=\int g_\sigma\,\dd\lambda$,
$\bar\gamma=\langle g\rangle$ and $\|P\|_h=\max_{\T}|P|e^{-h}$.
Choose polynomials $B_\sigma$ with $B_\sigma(0)=1$ and
$|B_\sigma|\le\exp(g_\sigma-\gamma_\sigma+\bar\gamma/2)$ on $\T$,
by approximating $g_\sigma-\gamma_\sigma$ by the real part of a
polynomial vanishing at zero and truncating its exponential.

First find $0\ne Q_*\in\mathcal O[x]$ and $k\in\N$ with
$\|\sigma Q_*\|_{kg_\sigma}\le1/2$ simultaneously. For
$e=\max\deg B_\sigma$ and $a=C_0k$, $C_0>e$ integral, use the
triangular basis $P_{j,\sigma}=x^jB_\sigma^k$ for $0\le j\le a-ek$
and $x^j$ for the remaining $ek$ indices through $a$.
The change of basis has determinant one. The product of coordinate
disks of radii $1/(2(a+1)\|P_{j,\sigma}\|_{kg_\sigma})$ has log
volume at least
\[
 dk(a-ek+1)\bar\gamma+2ek^2\sum_\sigma\min g_\sigma-O_E(a\log a).
\]
Take $C_0$ large, then $k$ large. Minkowski's theorem gives $Q_*$
since the coefficient lattice has log covolume $O_E(a)$.

We shall divide by $Q_*$, matching the values at the roots one
irreducible factor at a time. Put $s_*=\deg Q_*$, $l=Dm-s_*$
for large integers $m$ and a fixed sufficiently large $D$.
For a root $\alpha$ of degree $r$ over $E$ let $\alpha_{\sigma,i}$
be its conjugates above $\sigma$. Evaluating $\mathcal O[x]_{\le j}$
at these nodes gives a full lattice $\Gamma_j$ in $\C^{dr}$ for
$j\ge r-1$, by Vandermonde inversion and clearing denominators
of the powers through $j$. If $\alpha$ is not integral then
$\operatorname{covol}\Gamma_j\ll2^{-j}$, since equality in
$\Gamma_{j-1}\subseteq\Gamma_j$ would give a monic relation.

Let $b_{\sigma,i}$ bound the $kmg_\sigma$-norm of an interpolant
of degree at most $l$ equal to one at this node and zero at the
others over $\sigma$. We claim that for some $\delta>0$
\begin{equation}\label{tr:volume}
 \operatorname{covol}(\Gamma_{l-r+1})\prod_{\sigma,i} b_{\sigma,i}^2
                          \le e^{-4dr\delta m}.
\end{equation}
For $\alpha=0$, use $B_\sigma^{km}$ and take
$b_{\sigma,1}=\exp(km(\bar\gamma/2-\gamma_\sigma))$.
For roots of unity multiply the Lagrange polynomial by
$((1+\overline{\alpha_{\sigma,i}}x)/2)^{N_1m}$. For fixed
$0<\epsilon<k\langle g\rangle_\alpha$ we can use
$b_{\sigma,i}=C\exp(m(\epsilon-kg_\sigma(\alpha_{\sigma,i})))$,
by continuity near the node and geometric decay elsewhere for
a large integer $N_1$. In both cases take $D$ large enough for the degrees.
Otherwise multiply the Lagrange polynomial by
$(x/\alpha_{\sigma,i})^{l-r+1}$ if $|\alpha_{\sigma,i}|>1$
and leave it unchanged if not. Then
\[
 b_{\sigma,i}=C\exp(-km\min g_\sigma)\max(1,|\alpha_{\sigma,i}|)^{-l}
\]
suffices. For integral $\alpha$ in this case some modulus exceeds
one by Kronecker's theorem, since the omitted embeddings have the
same moduli. For nonintegral $\alpha$ use the covolume decay.
Thus in either case the logarithm of the left side of
\eqref{tr:volume} is at most $-c_\alpha l+O(m)$ with
$c_\alpha>0$ and the implied constant independent of $D$.
A common large $D$ works for all factors.

By \eqref{tr:volume} and Minkowski there is a nonzero
$\beta\in\Gamma_{l-r+1}$ with
$|\beta_{\sigma,i}|\le e^{-\delta m}/b_{\sigma,i}$. All entries
are nonzero as images of one field element. The vectors
$(\beta_{\sigma,i}\alpha_{\sigma,i}^j)_{\sigma,i}$, $0\le j<r$,
belong to $\Gamma_l$ by the degree bound. Their projections at
each $\sigma$ form a basis of $\C^r$ by Vandermonde inversion.
Express the target in these bases and for each $j$ round the
tuple of coordinates in $\mathcal O$. This gives a vector in the
$\mathcal O$-module $\Gamma_l$ with node errors
$O_{E,\alpha}(|\beta_{\sigma,i}|)$, since the coordinate errors
are bounded. Thus any target tuple becomes divisible at each
embedding by the corresponding factor upon subtracting an integral
polynomial and interpolated errors of weighted norm $O(e^{-\delta m})$,
both of degree at most $l$.

Let $R_m(M)$ be the supremum over targets of the least joint
error in degree at most $M$ with weights $kmg_\sigma$. For
$M\ge Dm$ divide successively by the factors with multiplicities,
first clearing their denominators. After removing factors of
degree $a'$ the degree is at most $M-a'$, since $l\le M-s_*$.
On multiplying back, the corrections have degrees at most $l+s_*$,
and errors grow by at most a fixed factor. If the factors
multiply to $c_0Q_*$, approximate the last quotient multiplied by
$\sigma(c_0)$ in degree $M-s_*$ and multiply back by $Q_*$ itself.
Thus, also for constant $Q_*$,
\[
 R_m(M)\le C e^{-\delta m}+\tfrac12 R_{m-1}(M-s_*).
\]
As $M-s_*\ge D(m-1)$ we may iterate down to a fixed $m_0$ where
coefficientwise rounding costs $O(1+M)$. Taking $m=\lfloor L/k\rfloor$
proves \eqref{tr:cover}, with a possibly smaller rate, since changing
the exponent by less than $k$ costs a bounded factor. For bounded
$L$ round directly. A uniform change of weight by $\epsilon$ costs
at most $e^{L\epsilon}$, so a finite subcover gives uniformity.
\end{proof}

\smallskip\noindent\emph{Preparing the weights.}
We shall round powers $p^L$ from both ends towards row $r=\tau bL$,
where $\tau$ is a small positive rational. For $t=j/(bL)$, the
two changes of basis in \eqref{tr:up}--\eqref{tr:down} supply
$2^{-|j-r|}$ and, if $j>r$, also $\mathcal C^{j-r}$.
This suggests the weights
\begin{equation}\label{tr:family}
 h_t=(1-t)\log F+t\log G+b\Phi(t)+b|t-\tau|\log2
          -b(t-\tau)_+\log\max(e^{-T_0},s),\quad 0\le t\le1 ,
\end{equation}
where $\Phi(t)=(\log2)\min(t,(1-t)/2)$ anticipates
\eqref{tr:geometric}. The Haar mean of $h_t$ is concave on $[0,\tau]$
and $[\tau,1]$, with values at $0,\tau,1$ given by
\[
 b\tau\log2,\qquad \tau(\bar g+b\log2),\qquad
 \bar g+b(1-\tau)(\log2-\langle\log\max(e^{-T_0},s)\rangle),\qquad
 \bar g=\langle\log G\rangle.
\]
By \eqref{tr:threshold} take $\tau<1/4$ small, then $T_0$ large,
to make all three positive, using $\langle\log s\rangle=0$.
The orbit means are thus uniformly positive at large orders.
We will retain $\langle\log G\rangle>-b\log2$ and arrange that
\begin{equation}\label{tr:positive}
 \begin{gathered}
 \text{all Haar and orbit means of all }h_t\text{ are positive},\\
 F>1,\qquad G>1\qquad\text{at every contact}.
 \end{gathered}
\end{equation}

\phantomsection\label{par:stability}We first explain how much
freedom we have to change $p$. Suppose $p'$ differs by $O(\epsilon)$
coefficientwise in $Z$ on $\T$ and near each contact has the form
\[
 p'=d_0p+D_*E,\qquad d_0=1+O(\epsilon),\qquad
 E=O(\epsilon s),\qquad\deg_Z E\le b-2 .
\]
Then \eqref{tr:disk}--\eqref{tr:lower} persist with $F'=|p'(x,0)|$
and $G'=(1-\delta)G$ for fixed $0<\delta<1$ and small $\epsilon$.
Indeed let $a^\pm=(\cos\vartheta)^b p^\pm$. The difference
\[
 |a^-|^2-(F^{2/b}\cos^2\vartheta+G^{2/b}\sin^2\vartheta)^b
\]
is nonnegative. Its odd part in $\vartheta$ is $\gg B$ by
\eqref{tr:lower}, its even part $O(\sin^2\vartheta)$ by equality at
zero. Decreasing $G$ adds at least $c_\delta\sin^2\vartheta$
since $F,G$ have positive minima. Using the odd and even estimates
on a sufficiently small fraction of the original difference and
nonnegativity on the rest gives a margin $\gg_\delta B+\sin^2\vartheta$. Compare the new difference with $|d_0|^2$
times the old one, both with decreased $G$, setting $d_0=1$
away from the contact neighborhoods. The even error is
$O(\epsilon\sin^2\vartheta)$ by equality at zero. Near contacts
the normalized change from $d_0a^\pm$ is
$x^4\eta(\cos\vartheta)^{b-2}E^\pm/4$. After removing $\eta$ every
odd term of the squared modulus error contains
$\sin\vartheta\cos\vartheta$ by even total degree. Thus the odd
error is $O(\epsilon B)$, also away from contacts where
$B\asymp\theta$. This preserves the margin and odd lower bound.
For fixed $v>0$ the segment from $p$ to $p'$ stays nonzero on
the boundary in \eqref{tr:disk} since $|a^-|$ is bounded below,
using \eqref{tr:curve} and the leading coefficient at the inactive
contact. The argument principle gives \eqref{tr:disk}. In particular
the margin yields uniformly, with the updated notation,
\begin{equation}\label{tr:uniform}
 |p^-|\asymp(1+w^2)^{b/2},\qquad
 |p^-|/F\ge1+c_2(sw+w^2)\quad(0\le w\le w_0).
\end{equation}

Write $b_{\rm in}$ for the original number of rows and
$A_0^*,A_{b_{\rm in}}^*$ for the polynomials of \eqref{eq:unmatched}.
Raise the tuple to a power $m$ making the two reduced edges monic
and the new degree $b=mb_{\rm in}\ge6$. This scales $h_t$ by $m$.
We take several copies, and in each embedding of each copy move
the zeros of the common edge factor $C$, normalized by $C(0)=1$,
slightly along the circle to make them distinct. To see that this
is allowed, write
\[
                    p=Cp_1+\mathcal C D_*p_2,\qquad
                    \deg_Z p_2\le b-2 .
\]
Indeed modulo $C$ both $x,\mathcal C$ are units. In this quotient $p$ vanishes at
$\pm x^2/\mathcal C$ by the two edge equations. Their difference
is a unit, hence the linear remainder on division by
$\mathcal C D_*$ vanishes identically, even for repeated roots
of $C$. Lift the quotient coefficientwise to obtain $p_2$.
Then $p_1=(p-\mathcal C D_*p_2)/C$ is polynomial of $Z$-degree at most $b$. For $C=1$ take $p_2=0$. Replacing $C$ by the moved factor
$C'$ with $C'(0)=1$ multiplies both edges by $d_0=C'/C$ and gives
$d_0p+(1-d_0)\mathcal C D_*p_2$ near each contact. There the leading
coefficient of the edges changes by $d_0/\bar d_0$ by reciprocity,
preserving \eqref{tr:phase}. Thus the stability argument applies.

We call these the ordinary copies. Choose the movements and
decrease of $G$ small enough to retain uniform positive margins
in $\langle\log G\rangle+b\log2$ and in the Haar and large-order
means of every $h_t$. The copies range over a fixed compact family
satisfying \eqref{tr:uniform}, allowing roots to coincide in its
closure. For any fixed number of copies we can move the roots to
distinct primitive $q$th roots in each embedding for a common large
prime $q$, avoiding contacts and unmatched roots.

\smallskip\noindent\emph{Controlling the weights at roots of unity.}
We modify one copy to complete the common factor to a
cyclotomic polynomial and increase the weights at the remaining
low orders. Multiplying by $k-1$ ordinary copies will restore
both inequalities of \eqref{tr:lower}. Only then do we decide
how many further copies are needed to ensure positive means.

At one embedding let $C_{\rm all}$ be the product of the moved
common factors of all copies. For a fixed large $N_0$ specified
below we need
\[
 \Lambda_0=\Phi_q/C_{\rm all},\qquad
 \rho_0=\sum_{\Lambda_0(z)=0}t_z\frac{x}{z-x}=O(x^{N_0}),
 \qquad t_z>0,\quad\sum_z t_z<1/4 .
\]
Here $\Phi_q$ is the $q$th cyclotomic polynomial. On the grid
$z^q=1$ take weights proportional to
\[
                   \prod_{u^q=1,\ \Lambda_0(u)\ne0}
                              |z^{N_0}-u^{N_0}|^2 .
\]
For $q>N_0$ these are positive precisely at the zeros of
$\Lambda_0$. The product has frequencies divisible by $N_0$ of
absolute value at most $N_0(1+\deg C_{\rm all})$. Once the number
of copies is fixed, take $q>N_0(2+\deg C_{\rm all})$ at every
embedding. None of these frequencies is congruent modulo $q$ to
any $1\le j<N_0$. Hence $\sum_z t_z z^{-j}=0$ for all such $j$
by orthogonality on the grid.

Take $h\ge N_0$ divisible by all contact orders and all orders of
zeros of $\Lambda_0$ in every embedding. Further divisibility will
be imposed later. With $z=x^h$ and $\ell\ge2$ put
\[
 D_\ell(z)=\sum_{j=0}^{\ell-1}z^j,\qquad
 \Lambda=\Lambda_0D_\ell(z),\qquad
 R_0=\rho_0-\frac{zD_\ell'(z)}{2\ell D_\ell(z)},\quad
 T=\Lambda(1+R_0),\qquad S=-\Lambda R_0 .
\]
Then $T,S$ are polynomials with $T(0)=1$ and $S=O(x^{N_0})$.
On the closed disk away from the poles, $\Re R_0>-3/8$, since
$\Re(x/(z_0-x))\ge-1/2$ for $|z_0|=1$. Thus $T$ has no zeros
there, $|S|\le|T|$ and $|T|\ge|\Lambda|/2$. These conclusions
extend over the poles, which cancel the simple zeros of $\Lambda$.
At $x^h=1$,
\[
 T/\ell=\Lambda_0(1+\rho_0-a),\qquad a=(\ell-1)/(4\ell)\in[1/8,1/4].
\]
This expression is continuous and nonzero on $\T\times[1/8,1/4]$
after removal of the poles, with values $-t_z z\Lambda_0'(z)$
there. Thus $|T|\asymp_{\Lambda_0,\rho_0}\ell$ at such points,
uniformly in $h$. At the contacts $|S|<|T|$.

The expression $Tp+Sp^\#$ would have the desired edges, but at
zeros of $\Lambda=T+S$ its two ray moduli agree. We modify
the second term, allowing a ratio at most $1+CB$ for this copy.
Let $p$ be the copy in question with edges $A_0,A_b$.
On $\T$ set $D=\delta s^{2b+8}$, interpreted as a Laurent
polynomial by $s^2=\bar\kappa\mathcal C^2/x^3$. Fix $\delta>0$ sufficiently
small so $0\le D\le1/2$. Define
\[
 \omega=\mathcal C Z/x^2,\qquad
 j=\frac{\omega^2((1-\omega)A_0+(1+\omega)A_b)}{2\mathcal C^b},
 \qquad p_A=Tp+S\big((1-D)p^\#+Dj\big).
\]
The cubic $j$ interpolates the edges and vanishes to second order
at $Z=0$. The factor $D$ removes its poles at the contacts
and makes $Dj$ vanish there. Choose $N_0$ larger than the pole
orders at zero of $Dj,(1-D)p^\#$, using the uniform degree bound
per copy. Then $p_A$ is polynomial and $p_A(0,0)=1$.
Its edges are $\Lambda A_0,\Lambda A_b$, and $p_A=\Lambda p$
at the contacts, giving the new phase by reciprocity.

Put $\alpha=S/T$, $r(w)=(p^\#)^-/p^-$ and
$E(w)=1+\alpha(1-D)r(w)$. We have, off the contacts,
\begin{equation}\label{tr:compare}
 |E(w)|\gg D+B,\qquad D |j^\pm|/|p^-|\ll\delta B^2,\qquad
 |p_A^-|\asymp |T E(w)p^-|.
\end{equation}
The first follows from $|r|\le1-cB$ and $1-D\ge1/2$.
For the second,
$\omega^\pm=\pm\ii sw$ gives
$|j^\pm|/|p^-|\ll s^{2-b}\theta^2$ for $b\ge6$.
Now use $\eta\ge s^2/64$. These two estimates give the third
with relative error $O(\delta B)$. At contacts $r=1$ and
$E=\Lambda/T\ne0$. Replacing $\alpha$ by $t\alpha$ for $0\le t\le1$
preserves nonvanishing, since $|\alpha|<1$ at the contacts and
the estimates elsewhere use only $|\alpha|\le1$. Thus
\eqref{tr:curve} and the argument principle transfer
\eqref{tr:disk} from $Tp$ to $p_A$ for fixed $v>0$, using the
leading coefficient of $(T+tS)p$ at the inactive contact.
For $P=p+\alpha(1-D)p^\#$ the identity
\[
 |P^-|^2-|P^+|^2=
       (1-|\alpha(1-D)|^2)(|p^-|^2-|p^+|^2)
\]
and the relative error bound imply $|p_A^+|/|p_A^-|\le1+C B$.

To obtain the other inequality after multiplication, we need an
estimate relative to $F_A=|p_A(x,0)|$, which itself may be small.
We claim that
\begin{equation}\label{tr:modifier}
 \frac{|p_A^-|}{F_A}\ge1-C(sw+w^2)\quad(0\le w\le w_0),
 \qquad
 \frac{|p_A^-|}{F_A}\gg(1+w^2)^{b/2}(1+w)^{-3}\quad(w\ge w_0).
\end{equation}
For $|\eta_1|,|z_1|\le1$ the elementary estimate
\[
 \left|\frac{1+\eta_1 z_1}{1+z_1}\right|
 \ge\frac{1-|\eta_1|^2}{2|1-\eta_1|}
\]
for nonzero denominators follows by taking real parts in
\[
 \frac{1+\eta_1z_1}{(1-\eta_1)(1+z_1)}
     =\frac{\eta_1}{1-\eta_1}+\frac{1}{1+z_1}.
\]
Use $\eta_1=r(w)/r(0)$ and $z_1=\alpha(1-D)r(0)$.
On each closed circle arc between contacts, $r$ is smooth in the
angle and $\vartheta$, with uniformly bounded derivatives, by
\eqref{tr:uniform}. It is identically one at the contacts, so
$r-1$ and its first two $\vartheta$-derivatives are $O(s)$.
Near zero $r(-w)=1/\overline{r(w)}$, hence $r'(0)/r(0)$ is real.
It follows that for small $w>0$,
$|1-\eta_1|\ll sw$, $\Im\eta_1=O(sw^2)$ and
$1-\Re\eta_1\gg sw$. Therefore
\[
 \frac{1-|\eta_1|^2}{2|1-\eta_1|}
 =\frac{1-\Re\eta_1}{|1-\eta_1|}-\frac{|1-\eta_1|}{2}
 \ge1-C(w^2+sw).
\]
For $w\ge w_0$, use $|1-\eta_1|\ll s$ and
$1-|\eta_1|\gg s(1+w)^{-3}$. Together with
\eqref{tr:compare} and the identity $F_A=|T E(0)|F$ this proves
\eqref{tr:modifier}. At the contacts the ratio $E(w)/E(0)$ is one.

Multiply by $k-1$ ordinary copies, obtaining $p_W$ of degree
$b_W=kb$. For large fixed $k$ we have
\[
 |p_W^+|/|p_W^-|\le(1+CB)(1-cB)^{k-1}
               \le e^{-((k-1)c-C)B}\le1-c'B .
\]
Write $F_W=|p_W(x,0)|$, $R=|p_W^-|/F_W$. For $w\le w_0$,
put $z=sw+w^2$ and take $w_0$ small enough that $Cz\le1/2$.
By \eqref{tr:uniform} and \eqref{tr:modifier},
$R\ge(1-Cz)(1+c_2 z)^{k-1}\ge1+c'w^2$ for large $k$.
For $w\ge w_0$ the modified ratio is bounded below by a positive
constant and the ordinary ratios uniformly exceed one, so we can
also require $R\ge2$ there. Fix such a $k$.

Put $H_0=\min(1,(s+|\Lambda/T|)^{2b+8})$. Since $r-1=O(s)$,
$|\Lambda/T|\le |E(w)|+O(s)$, and \eqref{tr:compare} gives
$|E(w)|\gg s^{2b+8}$. Since $|E(w)|\le2$, we get
$H_0\ll s^{2b+8}+|E(w)|^{2b+8}\ll |E(w)|$.
This holds also at the contacts, where $H_0\gg_{\Lambda_0,\rho_0}1$ by the formula for
$T/\ell$. By \eqref{tr:compare}, $|T|H_0\ll F_A\ll |T|$.
Using the uniform lower bounds for $F,G$ of the ordinary copies,
we obtain
\[
 R\gg_k H_0(1+w^2)^{b_W/2},\qquad F_W\gg_k |T|H_0 .
\]
Consequently $R^{2/b_W}-1\gg_k H_0^{2/b_W}w^2$, using the small
$w$ estimate and $R^{2/b_W}-1\ge(1-2^{-2/b_W})R^{2/b_W}$
for $R\ge2$. This proves \eqref{tr:lower} with $G_W=c_3(k)H_0F_W$
for small $c_3(k)>0$, and $\min(F_W,G_W)\gg_k|T|H_0^2$.

The loss in the means is bounded independently of $q,h,\ell$
and the number of further copies, as is the choice of $k$.
For Haar measure use $H_0\gg s^{2b+8}$ and Jensen for $T$
and $\mathcal C$. On orbits of sufficiently large order,
$\log s$ and $\log|\Phi_q|$ have nonnegative means by the
absolute norm, since the omitted embeddings duplicate the
absolute values. The means of $\log|C_{\rm all}|$ have upper
limit at most zero by equidistribution applied to
$\log\max(\epsilon,|C_{\rm all}|)$ and Jensen as $\epsilon\downarrow0$.
Hence $\langle\log|\Lambda_0|\rangle_\zeta\ge-1$ above a cutoff
exceeding $q$ and every contact order, independent of $h,\ell$. If $D_\ell(\zeta^h)\ne0$, use its norm
and $|T|\ge|\Lambda|/2$. Otherwise $D_\ell$ vanishes on the
whole orbit and differentiation gives
$|T|=|\Lambda_0|/(2|1-x^h|)\ge|\Lambda_0|/4$. In either case
\[
 \langle\log\min(F_W,G_W)\rangle_\zeta
 \ge -C_k+\langle\log|\Lambda_0|\rangle_\zeta
           +(4b+16)\langle\log s\rangle_\zeta\ge -C_k-1 .
\]
Since $\log\max(e^{-T_0},s)\le\log8$, this also bounds the loss
in \eqref{tr:family}.

We can thus choose the number of additional ordinary copies
before choosing $q$. In fact, each contributes a fixed positive
amount to the Haar and high-order means in \eqref{tr:family}
and to the joint mean of $\log G+b\log2$. Take enough of them to
make these means positive, then choose $q$, move the roots and
construct $\Lambda_0,\rho_0$. Now fix the cutoff and require $h$
to be divisible by every order up to it.
At the finitely many remaining points, including the contacts,
the bounds for $H_0$ and $|T|\gg\ell$ make both weights arbitrarily
large upon increasing $\ell$. The product of all copies now
satisfies \eqref{tr:positive} and retains
$\langle\log G\rangle>-b\log2$ for its new degree $b$. Its edges
are integral and monic. In fact, writing $m'$ for the product of
the initial exponent $m$ and the total number of copies, we have
obtained at each embedding the images of the two polynomials
\[
       \Phi_q(x)D_\ell(x^h)(A_j^*)^{m'}\qquad(j=0,b_{\rm in}),
\]
where $b_{\rm in}$ is the original $Z$-degree. This follows
from $C_{\rm all}\Lambda_0=\Phi_q$ and normalization at zero.
In particular the degree of each edge is now the same in all
embeddings, even if the original common factors had different
degrees. In what follows $b=m'b_{\rm in}$ and the notation
$N,p,F,G$ refers to the final tuple.

\subsection{Integral approximation and completion of the proof}\label{sec:round}

Take $L$ a large multiple of the denominator of $\tau$, the contact
orders and the orders of all $\rho_\ell$. Put $n=bL$, $r=\tau n$
and $d'=n-2$. We will allow degrees of order $L^2$ in $x$.
This lets us match a growing number of Taylor coefficients without
affecting the exponential saving in \eqref{tr:cover}.

\smallskip\noindent\emph{Fixing the edges.}
The variations of $p$ preserving both edges are exactly
$D_*E$ with $\deg_Z E\le b-2$, since $x^4-\mathcal C^2Z^2$ is
primitive over $\C[x]$ and the variation vanishes at
$Z=\pm x^2/\mathcal C$. Thus in degree $n$ we have
\begin{equation}\label{tr:delta}
 U^nD_* Z^j=D_j:=x^4\mathcal C^2 y U^{d'-j}V^j\in\mathcal O[x,y]
                 \qquad(0\le j\le d').
\end{equation}
We need a starting polynomial $R_{\rm ref}=U^b p_{\rm ref}$ over
$\mathcal O$ with edges $A_0,A_b$ of $U^b p$. These edges satisfy
$A_b\equiv A_0\bmod x^2$ and $A_b\equiv(-1)^bA_0\bmod\mathcal C$
by retaining only the extreme terms. Choose $J\in\mathcal O[x]$
divisible by $\mathcal C^b$ and congruent to one modulo $x^{2b}$,
by truncating the reciprocal of $\mathcal C^b$ and multiplying back.
With $\epsilon_b=(-1)^{b-1}$ put
\[
 R_{\rm ref}=J(1+y)^{b-1}(A_b y+A_0)
           +(1-J)(y-1)^{b-1}(A_b y+\epsilon_b A_0).
\]
Indeed, writing $\omega=\mathcal C Z/x^2$ gives
\[
 2\mathcal C^b p_{\rm ref}=
 J(A_b+A_0+\omega(A_b-A_0))+
 (1-J)\omega^{b-1}(A_b+\epsilon_b A_0+\omega(A_b-\epsilon_b A_0)).
\]
The congruences remove the apparent poles, so $p_{\rm ref}\in\C[x,Z]$.
Integrality is needed only for $R_{\rm ref}$.

In rounding the low powers of $x$ below, a discrepancy in row
zero would lack the factor $\sin\vartheta$ supplied by every
positive power of $Z$. We make these first $2r$ steps exact in
that row. Keeping the edges and contact values fixed, set
\[
 p_L=p+D_*\mathcal C\sum_{i=0}^{2r-1}\delta_i x^i,\qquad
 C_L=p_L(x,0),\qquad R_L=U^b p_L .
\]
For $C_{\rm ref}=p_{\rm ref}(x,0)$ we have $C_L\equiv C_{\rm ref}
\bmod x^4$ by edge preservation. Choose the tuples $\delta_i$
successively so that under the simultaneous embedding
\begin{equation}\label{tr:initial}
 [x^i]\frac{4(C_L^L-C_{\rm ref}^L)}{x^4\mathcal C}
       \in 2^{-\lfloor i/2\rfloor}\mathcal O\qquad (0\le i<2r).
\end{equation}
The left side is $L\delta_i$ plus known terms since $C_L(0)=1$.
Rounding in $\mathcal O$ gives $|\delta_{i,\sigma}|\ll_E
2^{-\lfloor i/2\rfloor}/L$. Thus the perturbation and its first two
angular derivatives are $O(1/L)$ by geometric summation. The
\hyperref[par:stability]{stability argument} gives
\eqref{tr:disk}--\eqref{tr:lower} uniformly for $F_L=|C_L|$ and a
slightly decreased $G$. By compactness and equidistribution take
this decrease small enough for \eqref{tr:positive} and the strict
threshold to persist. Since $\log F_L-\log F=O(1/L)$, replacing $F$
by $F_L$ in \eqref{tr:family} costs only a bounded factor in
\eqref{tr:cover}. Put
\[
 H_1=(G/F_L)^{1/b},\qquad g_j=L\log F_L+j\log H_1,\qquad
 e_j=n\Phi(j/n).
\]

\smallskip\noindent\emph{Rounding from the two ends.}
Starting from $S=R_{\rm ref}^L$ we seek $S\in\mathcal O[x,y]$
with the same edges and
\begin{equation}\label{tr:errors}
 \begin{gathered}
 R_L^L-S=\sum_{j=0}^{d'}D_j(E_j^{(1)}+E_j^{(2)}),\qquad
             |E_j^{(2)}|\le e^{-cL} e^{g_j+e_j},\\
 |E_j^{(1)}|\ll 2^j s e^{g_j}\quad(1\le j<r),\qquad
 E_j^{(1)}=0\quad\text{otherwise}.
 \end{gathered}
\end{equation}
All identities are at each embedding. Call the coefficient of $D_j$
row $j$ and allow degree $M+j$ in $x$, $M=C_*L^2$ for a sufficiently
large fixed integer $C_*$. The initial degrees are $O(L^2)$ by
factoring the difference of powers and using \eqref{tr:delta}.
We add to $S$ multiples over $\mathcal O[x]$ of the integral forms
\begin{align}
 D_j\left(\frac{x^2}{1+y}\right)^i
  &=2^{-i}\sum_{h=0}^i(-1)^h\binom ih
         x^{2(i-h)}\mathcal C^h D_{j+h} &&(0\le i\le r-j),\label{tr:up}\\
 D_j\left(\frac{\mathcal C}{y-1}\right)^i
  &=2^{-i}\sum_{h=0}^i(-1)^{i-h}\binom ih
         \mathcal C^{i-h}x^{2h} D_{j-h} &&(0\le i\le j-r).\label{tr:down}
\end{align}
Indeed $2x^2/(1+y)=x^2-\mathcal C Z$ and
$2\mathcal C/(y-1)=x^2/Z-\mathcal C$. Degrees shift by $\pm h$
in rows $j\pm h$, so it suffices to check the diagonal. Apply
\eqref{tr:up} in rows $0,\ldots,r-1$ and \eqref{tr:down} in rows
$d',\ldots,r$. Neither operation crosses row $r$ or disturbs a
finished row.

For $j<r$ first dispose of the powers $x^i$, $0\le i<2(r-j)$,
in increasing order. Put $l_i=\lfloor i/2\rfloor$, $t_j=\lfloor j/b\rfloor$,
$\gamma_\sigma=\int\log G_\sigma\,\dd\lambda$ and
$\bar g=\langle\log G\rangle$. As in Lemma~\ref{lem:cover} choose
polynomials $P_\sigma^*$ with $P_\sigma^*(0)=1$ and $|P_\sigma^*|\le e^{-\gamma_\sigma+
\epsilon}G_\sigma$ on $\T$, taking $0<\epsilon<\bar g+b\log2$.
For the current tuple $u_i$ of coefficients of $x^i$, choose
$\alpha_i\in\mathcal O$ with
\[
 \Delta_{i,\sigma}=u_{i,\sigma}-2^{-l_i}\sigma\alpha_i,\qquad
 |\Delta_{i,\sigma}|\ll_E 2^{-l_i}e^{t_j(\gamma_\sigma-\bar g)}.
\]
Indeed, for radii with product one, Minkowski gives a nonzero
element of $\mathcal O$ whose conjugate moduli are at most a fixed
multiple of these radii. Multiplying an integral basis by that
element gives a real basis of $\C^d$ in which to round.
Always take zero discrepancy if possible.

Subtract from this row the two terms
\[
 2^{-l_i}\alpha_i x^i\mathcal C+
      \Delta_i x^i\mathcal C C_L^{L-t_j}(P^*)^{t_j},
\]
where $P^*$ denotes the tuple of the $P_\sigma^*$.
Implement the first by \eqref{tr:up} with exponent $l_i$ and
multiplier $\alpha_i x^{i-2l_i}\mathcal C$. Assign the second to
$E_j^{(1)}$. The remainder is divisible by $x^{i+1}$ since all
auxiliary factors have constant term one. The error is
$\ll 2^{-l_i}s e^{g_j}e^{t_j(-\bar g+\epsilon)}\le
 2^{-l_i}2^j s e^{g_j}$ up to a bounded factor from rounding $j/b$.
Summing the geometric series gives the first errors of
\eqref{tr:errors}. In row zero every subtraction is exact by
\eqref{tr:initial}. Indeed the initial row is
$4(C_L^L-C_{\rm ref}^L)/x^4$, and after division by $\mathcal C$
each exact step just erases its current coefficient.

For $j>r$ make the remainder divisible by $\mathcal C^{j-r}$
by successive divisions. For each contact $z$ let $L_z$ be its
quadratic Lagrange polynomial among the contacts. At stage
$m=0,\ldots,j-r-1$ divide by $\mathcal C^m$ and approximate the
three values of the quotient by those of a single
$P_m\in\mathcal O[x]$ of degree at most two. The errors $e_z$
are bounded uniformly at all embeddings by interpolating separately
then rounding the coefficients. Subtract in the original row
\[
 \mathcal C^m P_m+\mathcal C^m\sum_z e_z L_z(x)
                         ((1+\bar z x)/2)^{D_1 L},
\]
adding the first term times $D_j$ to $S$ and assigning the second
to $E_j^{(2)}$. The remainder is now divisible by $\mathcal C^{m+1}$.
Near contacts $s\le1$ and $g_j\ge c_1L$ for every $j$ by
\eqref{tr:positive}, so the sum of errors is $O(n)$ there and
satisfies \eqref{tr:errors}. Outside these fixed neighborhoods
the peak factors are $\le\lambda_*^{D_1L}$ in modulus for some
$\lambda_*<1$, while $s^m\le8^n$ and $g_j\ge-C_1L$. Choosing
the fixed integer $D_1$ sufficiently large gives the bound there as well.

In either direction the remaining row is $W_j P$, where the final
diagonal multiplier is
\[
 W_j=2^{j-r}x^{2(r-j)}\ (j\le r),\qquad
 W_j=(-\mathcal C/2)^{j-r}\ (j>r).
\]
Apply \eqref{tr:cover} to $P$ in degree $M+j-\deg W_j$ for $t=j/n$,
using \eqref{tr:up} or \eqref{tr:down} with $i=|j-r|$. This includes
row $r$ directly. The discrepancy times $W_j$ goes into $E_j^{(2)}$,
since with $F_L$ in \eqref{tr:family}
\[
 |W_j|e^{Lh_t-g_j-e_j}
      =\left(\frac{s}{\max(e^{-T_0},s)}\right)^{(j-r)_+}\le1 ,
\]
where the right side is one for $j\le r$. All preliminary terms
have degree $O(L^2)$ independently of $C_*$, since
$\deg C_L=O(L)$, $\deg P_\sigma^*=O(1)$ and $D_1$ is fixed.
Thus one large $C_*$ works throughout, as the final approximation
degrees are at least $M-3n$ and the polynomial prefactor in
\eqref{tr:cover} is absorbed by lowering the exponential rate.
This proves \eqref{tr:errors}.

\begin{proof}[Completion of the proof of Theorem~\ref{thm:rows}]
We impose reality by adding a reciprocal term and track the errors
of \eqref{tr:errors} as we do so. At each embedding let $S'$ run
along the real segment from $R_L^L$ to $S$, writing $S'=U^n p_{S'}$.
Take $M_0=O(L^2)$ divisible by the same orders as $L$ and larger
than $NL$, with $\deg_x p_{S'}<M_0-4n$ throughout, possible by
\eqref{tr:delta} and the degree bounds just proved. Put
\[
 Q_{S'}=S'+x^{M_0}\overline{S'}(1/x,y)=U^n q_{S'}(x,Z).
\]
By \eqref{tr:star}, $[Z^j]q_{S'}$ is polynomial of degree at most
$M_0-3n-j$ in $x$. The edges are $A_0^L(1+x^{M_0-NL})$ and
$A_b^L(1+x^{M_0-NL})$, nonzero at the contacts since the exponents
are multiples of their orders. Each term $U^{n-j}V^j[Z^j]q_{S'}$
has $x$-degree at most $M_0-2j$, so $Q_{S'}$ has bidegree $(M_0,n)$.

Set $x=X/\rho$. The coefficient of $t^j$ in
$\mathcal P_{q_{S'}}=I^n q_{S'}(x,\xi t)$ has degree at most
$(M_0-3n-j)+(n-j)+2j=M_0-2n$ in $X$. Hence
$H=(1+X)^{2n-M_0}\mathcal P_{q_{S'}}(x,t)$ is polynomial in $u,t$
and
\[
 Q_{S'}(X/\rho,y)=A(X/\rho)^n(1+X)^{M_0-2n}(1+y)^n H(u,t).
\]
For real $u,y$ at regular points the ratios of $Q_{S'}$ and of
the prefactor to their respective conjugates are both $X^{M_0}$
by reciprocity and $\rho^{M_0}=(\rho'/\rho)^n=1$.
As $\partial t/\partial y=2a/(1+y)^2\ne0$, this gives real values
of $H$ on an open real set, hence real coefficients. Also
$H(\ii,0)=1$ by the strict degree choice. At the inactive contact
$x_0$ the constant edge is $(-x_0^2)^n [Z^n]q_{S'}(x_0,Z)\ne0$,
so $A(x_0)\ne0$ gives $\deg_t H=n$.

Fix $v>0$. At the start of the segment, the ratio of reversed to
forward term in $\mathcal P_{q_{S'}}(x,-\ii v)$ is holomorphic on
the closed disk by \eqref{tr:disk}. Its boundary modulus is less
than one off the contacts by \eqref{tr:curve} and \eqref{tr:lower}.
At the contacts the ratio equals one by \eqref{tr:phase}, since
the reversed polynomial in $Z$ is $x^{M_0-NL}(p_L^\#)^L$,
using leading coefficients after clearing $I^n$ at the inactive
point. The maximum principle gives nonvanishing initially. To
continue along the segment we need only exclude boundary zeros.

On each closed arc put $a^\pm=(\cos\vartheta)^b p_L^\pm$,
$A_*=|a^-|$, $T^\pm=(a^\pm/A_*)^L$ and
$\zeta=\bar\kappa^n x^{M_0-3n}$. The normalized sum
$Y_{S'}=(\cos\vartheta)^n q_{S'}^-/A_*^L$ starts at
$Y=T^-+\zeta\overline{T^+}$. Pairing with the corresponding
difference $J=T^--\zeta\overline{T^+}$ cancels the mixed terms,
giving
\begin{equation}\label{tr:linear}
     \Re(Y\bar J)=1-|T^+|^2\ge1-e^{-2cLB}\gg\min(1,LB).
\end{equation}
For a row error $E_j$ write $z_j$ for its normalized contribution
to the forward term on the minus ray. The plus contribution is
$(-1)^jz_j$. Thus the effect on the pairing, up to sign and the
segment parameter, is
\[
 \Re\big((z_j+(-1)^j\zeta\bar z_j)\bar J\big)
          =\Re(z_j\overline{K_j}),\qquad K_j=J+(-1)^j\zeta\bar J .
\]
We have $|K_j|\le4$. At every contact $J=0$ for all $\vartheta$
by the phase condition. Also $K_0=0$ at $\vartheta=0$ and
$K_{d'}=0$ at $\pi/2$ since $T^+=T^-$ and $T^+=(-1)^nT^-$ there,
respectively. The normalized $a^\pm/A_*$ have modulus at most one
and bounded first and mixed derivatives in the circle angle and
$\vartheta$, by the uniform lower bound on $A_*$ and the estimates
after \eqref{tr:initial}. Hence first derivatives of their $L$th
powers are $O(L)$, mixed derivatives $O(L^2)$. Since
$\zeta$ depends only on the circle angle and has derivative
$O(L^2)$, mixed derivatives of $K_j$ are $O(L^3)$. Integrating
from the sides and corners, using comparability of $s$ with
distance to the nearest contact, yields
\[
 |K_j|\ll L^2s,\qquad
 |K_0|\ll L^3s\sin\vartheta,\qquad
 |K_{d'}|\ll L^3s\cos\vartheta .
\]

Write $\omega=H_1 w$, $U_*=\omega/\sqrt{1+\omega^2}$ and
$V_*=1/\sqrt{1+\omega^2}$. By \eqref{tr:delta} and \eqref{tr:lower},
\[
 |z_j|=\frac{\eta|E_j|\sin^j\vartheta\cos^{d'-j}\vartheta}{4A_*^L}
      \ll \eta|E_j| e^{-g_j} U_*^jV_*^{d'-j}.
\]
Indeed $A_*^L\ge F_L^L(\cos^2\vartheta+H_1^2\sin^2\vartheta)^{n/2}$
and $H_1\asymp1$. Thus $U_*V_*\asymp\theta$. Put
$q_*=2/(3\sqrt3)<1/2$, the maximum of $u(1-u^2)$ on $[0,1]$.
For $0<j<d'$ we have
\begin{equation}\label{tr:geometric}
 e^{e_j} U_*^jV_*^{d'-j}\ll U_*V_* ,
\end{equation}
since $e^{e_j}=2^{k_j}$, $k_j=\min(j,(n-j)/2)$, and after
removing $U_*V_*$ there remain at least $k_j-3/2$ powers of
$U_*V_*^2\le q_*$. At the ends use $V_*^{d'}\ll\cos\vartheta$
and $2U_*^{d'}\ll\sin\vartheta$. The bounds on $K_j$ now make
the total cost of $E_j^{(2)}$ at most $O(L^4 e^{-cL}B)$.

The first errors occur only for $1\le j<r$, where $n-3j\ge n/4$.
Using $V_*^{n-3j}\le\exp(-nU_*^2/8)$, we have
\[
 2^j U_*^j V_*^{d'-j}
   =2(2U_*V_*^2)^{j-1}U_* V_*^{n-3j}
   \ll (2q_*)^{j-1}\min(\theta,n^{-1/2}).
\]
Thus \eqref{tr:errors} and $|K_j|\le4$ give total cost
$O(s\eta\min(\theta,n^{-1/2}))=O(\min(B,L^{-1/2}))$.
This is $o(\min(1,LB))$ uniformly for $B>0$, splitting at
$LB=1$. Together with \eqref{tr:linear} this proves
$\Re(Y_{S'}\bar J)>0$ whenever $B>0$ for large $L$.

At the active contacts $w=0$ by \eqref{tr:curve}. The initial
normalized sum has modulus two and only the exponentially small
error in row zero can contribute. At the inactive contact
$w=\infty$, the initial modulus is again two and $\eta=0$, so
no error contributes. Clearing by $I^n$ preserves nonvanishing
there since $|I|w=v|\nu A|$ has positive limit. The argument
principle gives nonvanishing throughout the disk along the segment,
and the Cayley transformation gives the required half-plane condition.
The choices were independent of $v>0$.

At $S'=S$ the sums are conjugates of one $Q\in\mathcal O[x,y]$
since CM conjugation induces complex conjugation at every embedding.
By the construction of the edges their quotient is
$(A_0^*/A_{b_{\rm in}}^*)^{m'L}$ with $m'L=n/b_{\rm in}$, and
both edges are monic in $X$ since $\rho^{M_0}=1$. Their roots are
on the circle, giving the zero edge measures in
Proposition~\ref{two:formula}. Hence $Q$ has every property
in Theorem~\ref{thm:rows}, with $M=M_0$.
\end{proof}

\begin{proof}[Conclusion of the proof of Theorem~\ref{thm:main}]
Section~\ref{sec:kernels} proves the case $k\ge2$.
For $k=1$, Theorem~\ref{thm:rows} completes the proof of
Proposition~\ref{thm:binary} in Section~\ref{sec:construction}.
Writing $m(P)=(a/b)d_f$ with $a,b\in\Z_{>0}$, we obtain
$m(P^b)=aD_{f,1}$ with both degrees positive.
\end{proof}

\appendix
\section{Four rows with positive average logarithmic gain}\label{sec:four-rows}

\begin{proof}[Proof of Lemma~\ref{fr:rows}]
Write $a$ for the second active point and $b$ for the inactive
one. Reflection about $a/2$ interchanges $m_0$ and $m_a$.
Take $X,Y_0$ invariant under this reflection, so $u=v$ on
both. The two equations in \eqref{fr:cost} then amount to
\[
 \lambda_Y=\frac{-u(Z)-v(Z)}{v(Y_1)-u(Y_1)},\qquad
 u(X)=-\lambda_Yu(Y_1)-(1-\lambda_Y)u(Y_0).
\]
We shall interpolate between two rows $X_-,X_+$ with the same
outer intervals and with $u$ on either side of the required value.

Use the positions $a,b$ in the lemma and first omit the condition
at $b$. For the symmetric rows put $t=a/2$. For $X_-,X_+$ take
$h=1/5000$ and $d=3/4,1/10$, respectively. For $Y_0$ take
$h=1/25000$ and $d=1/4$.

Start with $D=1$. Put $D=0$ within distance $h$ of $0,a$,
leaving two outer intervals. Put $D(\pm s)=1+d\pm z$ for
$h<s<2h$ and reflect these values about $t$. Add $p,q$ on
the intervals of radius $2h$ centred at $t,t+1/2$, respectively.
Choose $(p,q,z)$ so that $D-1$ integrates to zero against
$1$, $\cos(2\pi(s-t))$ and $\pi\cot(\pi s)$, using symmetric
principal values. Reflection gives the other first harmonic
condition and $H_a=-H_0$. Nonnegativity gives positive slopes.

For $Y_1,Z$ use the following endpoints $s_1,\ldots,s_{13}$.
\[
\begin{array}{c|cc|rrrrrrrrrrrrr}
 &a&b&\multicolumn{13}{c}{1000s_j}\\ \hline
 Y_1&5/12&1/2&38&48&157&170&345&350&395&488&495&520&667&963&970\\
 Z&1/2&5/12&64&70&171&177&383&388&430&519&523&572&767&940&949
\end{array}
\]
On the successive intervals use the heights
\[
 (x_1,1,x_2,2,x_3,-1,0,x_4,-1,2,1,x_5)
\]
and put $D=0$ elsewhere. The outer intervals are $(s_2,s_6)$ and
$(s_{10},s_{12})$. Determine the five $x_j$ by integrating $D$
against
\[
 1,\quad\cos(2\pi s),\quad\sin(2\pi s),\quad
 \pi\cot(\pi s),\quad\pi\cot(\pi(s-a))
\]
and setting the results equal to $1,0,0,0,0$, respectively.

Write $B$ for the coefficient matrix in each system, with the
equations and variables in the orders just given. The first two
numerical columns are accurate to $.01$, the remaining entries to $.001$.
\[
\begin{array}{c|rr|rrrrr}
 &10^8\det B&10^3 u&\multicolumn{5}{c}{(p,q,z)\ \text{or}\ (x_1,\ldots,x_5)}\\ \hline
 X_-&-177.45&1.986& .246&.004&-.003\\
 X_+&-177.45&4.267& .885&.015&-.009\\
 Y_0&-7.10&1.079& .472&.278&.000\\
 Y_1&4.74&-64.404&-.356&1.822&1.639&-.858&-.189\\
 Z&1.12&-63.883&-.304&1.540&1.931&-.285&-.104
\end{array}
\]
Each row therefore has an open interval of strict slack.
For both $X_\pm$ we have $\Im z_2<-.00014$, and for $Y_0$
we have $\Re z_2<-.00070$, $\Im z_2>.00121$. For the other
two rows the errors in $10^3v$ are less than $.01$ and those
in all other entries less than $.001$.
\[
\begin{array}{c|r|rr|rr}
 &10^3v&\pi J_0&\pi J_a&\Re z_2&\Im z_2\\ \hline
 Y_1&99.389&15.133&1.646&-1.556&1.936\\
 Z&53.993&10.745&.148&-.673&3.393
\end{array}
\]
We give details for checking the bounds with rational arithmetic.
With $s$ as the upper endpoint, the primitives for the five
moments, $\pi J_c$ ($c=0,a$), $z_2$ and $m_c$ are, respectively,
\[
 \begin{gathered}
 s,\quad\frac{\sin(2\pi s)}{2\pi},\quad-\frac{\cos(2\pi s)}{2\pi},
 \quad\log|\sin\pi s|,\quad\log|\sin\pi(s-a)|,\\
 -\cot(\pi(s-c)),\qquad \tfrac12e(-2s),\qquad
 -T(s-c),\qquad T(s)=\Cl(2\pi s)/\pi .
 \end{gathered}
\]
For the symmetric systems use the linear combination giving
the shifted cosine. The primitive for $\pi J_c$ is needed only on
the intervals of nonzero height in $Y_1,Z$, which avoid $c$. Subtract endpoint values on each interval
and use Cramer's rule, expanding the determinants by permutations.
For instance the first row of $B$ in the symmetric case is
$(4h,4h,0)$, giving $p+q=1-d$. Evaluate $u,v,z_2,J_c$ with
the resulting quotients of determinants before rounding.

The following bounds suffice for the interval arithmetic. Enclose
$\pi$ by taking twenty terms of each series in
$16\arctan(1/5)-4\arctan(1/239)$ with the alternating remainders.
For sine and cosine reduce to $[-\pi/2,\pi/2]$ and use Taylor
polynomials through degree $30$ with error at most $(\pi/2)^{31}/31!$.
For logarithms scale by powers of two to $1\le x\le2$ and use
\[
 \log x=2\sum_{j=0}^{23}\frac{w^{2j+1}}{2j+1}+E,\qquad
 w=\frac{x-1}{x+1},\qquad |E|\le\frac{2|w|^{49}}{49(1-w^2)}.
\]
Reduce to $|s|\le1/2$. We have $T(0)=0$ and for $s\ne0$ use
\[
 T(s)=2s\left(1-\log(2\pi|s|)
       +\sum_{k=1}^8\frac{c_k s^{2k}}{k(2k+1)}\right)+E',
 \qquad |E'|<10^{-7},
\]
where $(c_1,c_2,c_3,c_4)=(\pi^2/6,\pi^4/90,\pi^6/945,\pi^8/9450)$
and $c_5=\cdots=c_8=1$. Indeed the sine product gives the infinite
series with coefficients $\zeta(2k)$. For $k\ge5$,
$\zeta(2k)-1\le(11/9)4^{-k}$ by the integral test, giving the bound
$\frac{11}{9\cdot55}\sum_{k\ge5}16^{-k}
+\frac2{171}\sum_{k\ge9}4^{-k}<10^{-7}$.

It remains to impose $H_b=0$. Near $b$ the present levels are
$e_b-1$, where $e_b=2$ in the symmetric cases and $e_b=0$
otherwise. For a common small $\epsilon>0$, put
\[
 D(b\pm s)=
 \begin{cases}
 e_b,&0\le s<\epsilon^2,\\
 e_b-\tfrac12\pm w/\log(1/\epsilon),&\epsilon^2<s<\epsilon.
 \end{cases}
\]
For symmetric rows reflect the change about $t$ as well. The
reflected interval misses all three contacts. For bounded $w$
the previous equations change by $o(1)$, while the coefficient of
$w$ in $\pi H_b$ is
$2\log(\sin(\pi\epsilon)/\sin(\pi\epsilon^2))/\log(1/\epsilon)+o(1)\to2$.
Thus the enlarged systems have block triangular limits with
invertible diagonal blocks $B,2$. Solving them anew, we have
bounded $w$ and convergence of the other heights to their previous
values. The changes in the costs from the new intervals are
$O(\epsilon|\log\epsilon|)$, so all strict bounds persist for
small enough $\epsilon$.

The two formulas at the start of the proof now give
$.060<\lambda_Y<.061$ and a required value of $u(X)$ between
$.0027$ and $.0031$. Take the corresponding convex combination
of $X_-$ and $X_+$. Their outer intervals agree, both have strict slack near $t=a/2$,
and the bound on $\Im z_2$ persists by linearity. This proves \eqref{fr:cost}
with all four required lower bounds. Finally
$\mathcal G>.00008\cdot.0013\cdot 3.3^{14}>1$.
\end{proof}

\section*{Acknowledgements}
X.~Guo is supported by the National Natural Science Foundation of
China (Grant No.~12231009). Z.~Tao is supported by the Natural
Science Foundation of Anhui Province (Grant No.~2508085QA017).

We used OpenAI's Codex (GPT-6) to develop and simplify arguments,
draft parts of the manuscript, and check calculations. We take full
responsibility for the mathematics and the exposition.

\end{document}